\documentclass{amsart}

\usepackage{amssymb}
\usepackage{microtype}
\usepackage{tikz-cd}
\usepackage[bookmarksnumbered,bookmarksopen,colorlinks,
citecolor=blue,linkcolor=blue,urlcolor=blue,pagebackref]{hyperref}
\hypersetup{pdftitle={Almost flat manifolds bound},
 pdfauthor={Fei Han, Ruizhi Huang, Kefeng Liu, Chao Qian, Zizhou Tang, Xueyuan Wan},
 pdfkeywords={almost flat manifolds, holonomy, bordism, fixed points}}

\newtheorem{theorem}{Theorem}[section]
\newtheorem{proposition}[theorem]{Proposition}
\newtheorem{lemma}[theorem]{Lemma}
\newtheorem{corollary}[theorem]{Corollary}

\theoremstyle{definition}

\newcommand{\qqed}{\hfill\Box}
\newcommand{\F}{\mathbb F_2}
\newcommand{\Z}{\mathbb Z}
\newcommand{\Q}{\mathbb Q}
\newcommand{\R}{\mathbb R}
\newcommand{\C}{\mathbb C}
\newcommand{\N}{\mathfrak N}
\newcommand{\gL}{\mathfrak l}
\newcommand{\gP}{\mathfrak p}
\newcommand{\gA}{\mathfrak a}
\newcommand{\gF}{\mathfrak f}
\newcommand{\wt}{\omega_t}
\newcommand{\pair}[2]{\langle #1,#2\rangle}
\DeclareMathOperator{\Aut}{Aut}
\DeclareMathOperator{\Fix}{Fix}
\DeclareMathOperator{\ind}{ind}

\begin{document}

\title{Almost flat manifolds bound}

\author[F. Han]{Fei Han}
\address{Department of Mathematics,
National University of Singapore, Singapore 119076}

\email{mathanf@nus.edu.sg}

\author[R. Huang]{Ruizhi Huang}
\address{State Key Laboratory of Mathematical Sciences \& Institute of Mathematics, Academy of Mathematics and Systems Science, Chinese Academy of Sciences, Beijing 100190, China
	\newline
	\indent School of Mathematical Sciences, University of Chinese Academy of Sciences, Beijing 100049, China}
\email{huangrz@amss.ac.cn}
\urladdr{https://sites.google.com/site/hrzsea/}

\author[K. Liu]{Kefeng Liu}
\address{Mathematical Sciences Research Center, Chongqing University of Technology, Chongqing 400054, China}
\email{kefengliu@cqut.edu.cn}

\author[C. Qian]{Chao Qian}
\address{School of Mathematics and Statistics, Beijing Institute of Technology, Beijing 100081, China}
\email{6120150035@bit.edu.cn}

\author[Z. Tang]{Zizhou Tang}
\address{Chern Institute of Mathematics \& LPMC, Nankai University, Tianjin 300071, China}
\email{zztang@nankai.edu.cn}

\author[X. Wan]{Xueyuan Wan}
\address{Mathematical Sciences Research Center, Chongqing University of Technology, Chongqing 400054, China}
\email{xwan@cqut.edu.cn}

\date{}

\begin{abstract}
We prove the Farrell-Zdravkovska-Yau conjecture that every closed
almost flat manifold bounds a compact smooth manifold.
\end{abstract}

\maketitle

\setcounter{tocdepth}{2}
{\small\tableofcontents}
\newpage

\section{Introduction}

A closed manifold $M$ is said to be \emph{almost flat} if, for every
$\epsilon>0$, there exists a Riemannian metric $g_\epsilon$ on $M$ such that
\[
 \operatorname{diam}(M,g_\epsilon)\leq 1,\quad |K_{g_\epsilon}|<\epsilon,
\]
where $K_{g_\epsilon}$ denotes the sectional curvature.
Throughout the paper we assume $\dim M>0$ and impose the condition
on each component. In dimension one the curvature condition is vacuous.

By Gromov~\cite{Gro78}, every connected almost flat manifold is
finitely covered by a nilmanifold. Furthermore, Ruh~\cite{Ruh82} proved that every
connected almost flat manifold is diffeomorphic to an infranilmanifold.
On the topological side, Farrell and Hsiang~\cite[Theorem~6.4]{FH83}
showed that a closed connected aspherical manifold of positive
dimension $n\ne3,4$ with virtually nilpotent fundamental group
is homeomorphic to an almost flat manifold.

Farrell and Zdravkovska~\cite{FZ83} and, independently, Yau~\cite{Yau93}
conjectured that every almost flat manifold bounds a compact smooth
manifold. Hamrick and Royster~\cite{HR82} proved the conjecture for
flat manifolds by studying the fixed point sets of involutions.

For nilmanifolds the conjecture follows from Thom's cobordism
theorem \cite[Th\'eor\`eme IV.10]{Tho54}, since their tangent bundles
are trivial. Moreover, odd degree coverings preserve Stiefel-Whitney
numbers. The difficulty therefore lies in passing to a quotient
by a free affine action of a finite group of even order.

We prove the conjecture in full generality.

\begin{theorem}\label{thm:bounds}
Every closed almost flat manifold of positive dimension bounds a compact
smooth manifold. If the manifold is oriented, the filling can be chosen
to be oriented with the given boundary orientation.
\end{theorem}

We deduce Theorem~\ref{thm:bounds} from a stronger result,
Theorem~\ref{thm:holonomy}, on the classifying map of a covering
by a nilmanifold. Let $M$ be a connected almost flat
$n$-manifold and fix an infranilmanifold presentation $M=\Gamma\backslash L$
\cite[p.~292]{DF16}, where $L$ is a connected simply connected
nilpotent Lie group and $\Gamma\leq L\rtimes\Aut(L)$ is discrete
and torsion-free, acting properly discontinuously and cocompactly
on $L$. The \emph{holonomy homomorphism}
$h\colon\Gamma\to\Aut(L)$ sends $(b,A)\in\Gamma$, acting by
$p\mapsto bA(p)$, to $A$. The image $G=h(\Gamma)$ is finite
and is called the \emph{holonomy group}. The kernel
$\Lambda=\Gamma\cap L$ is a uniform lattice in $L$.
We thus have an exact sequence and a regular covering
\[
 1\longrightarrow\Lambda\longrightarrow\Gamma
 \stackrel{h}{\longrightarrow}G\longrightarrow1,\quad
 q\colon X=\Lambda\backslash L\longrightarrow M .
\]
Here $X$ is a nilmanifold and $M=X/G$. We call $q$ the
\emph{holonomy covering} of $M$. Let $EG\to BG$ be a universal
principal $G$-bundle and let $f\colon M\to BG$ classify $q$.
Following Davis and Fang~\cite[p.~291]{DF16}, we call $f$ the
\emph{holonomy map} of $M$. Since $L$ is contractible, we may take
$B\Gamma=M$, in which case $f\simeq Bh$.

Several earlier results depend on how $G$ acts on the center of $L$.
Farrell and Zdravkovska~\cite{FZ83} proved the conjecture when
the action on the center is faithful or $|G|=2$. The case $4\nmid |G|$ follows as well, since the odd degree covering corresponding
to a $2$-Sylow subgroup has holonomy of order one or two.
Upadhyay~\cite{Upa01} treated the case where $L$ is two-step
nilpotent and $G$ is cyclic and acts trivially on the center.
Thuong~\cite{Thu15,Thu16} showed that every four-dimensional
infra-solvmanifold bounds and treated certain dihedral and
two-generator abelian holonomy groups under additional hypotheses
on the action on the center.

A remarkable result of Davis and Fang \cite[Theorem~1.1]{DF16}
establishes the conjecture when a $2$-Sylow subgroup of $G$
is cyclic or generalized quaternionic. 
Passing to an odd degree covering, they could assume that $G$
was a $2$-group with a unique involution, the case $G=1$ being
immediate. They chose a central translation of $X$ inducing an
involution on $M$. Using the unique involution in $G$, they
constructed a lift to $TM$ acting trivially over the fixed point
set. A bordism of vector bundles then showed that all
Stiefel-Whitney numbers vanish \cite[Lemma~2.5 and Theorem~2.7]{DF16}.
Xiong~\cite{Xio16} gave an equivariant proof for cyclic or
generalized quaternionic holonomy.

For almost flat spin$^c$ manifolds, Han, Huang and Zhang
reduced the problem to the parity of integral Wu numbers.
Write $\F=\Z/2$ and denote by $[M]_2$ the mod-$2$ fundamental
class and by $\omega_i(M)\in H^i(M;\F)$ the $i$-th Stiefel-Whitney
class of $TM$. In \cite[Theorems~1.1 and~1.2]{HHZ} they proved
the conjecture in dimensions at most nine. More generally, for an
integer $\ell\geq0$ and $n\leq9\cdot2^\ell$, their result holds if
$\omega_{3\cdot2^a}(M)$ is a polynomial in the mod-$2$ Wu classes
for each $1\leq a\leq\ell$.

For oriented $M$ write $[M]$ for the integral fundamental class.
In dimension $2m$, let $c$ be the first Chern class of the
determinant line bundle of the spin$^c$ structure. A key step
in their proof was to derive $2^m m!\mid\pair{c^m}{[M]}$ from
the Atiyah-Singer index theorem \cite[Lemma~3.5]{HHZ}.

The same divisibility also settled the spin$^c$ case
when a $2$-Sylow subgroup of $G$ is abelian with at most two
generators or contains a cyclic subgroup of index at most two
\cite[Theorem~1.4]{HHZ}. On the corresponding covering of odd degree,
they used representation theory to lift the Stiefel-Whitney classes
to integral polynomials in the determinant class and torsion Chern
classes. Only powers of the determinant class can then contribute
to the Stiefel-Whitney numbers \cite[Proposition~6.1]{HHZ}.

In general, however, vanishing of the mod-$2$ Wu numbers does
not suffice. Han, Huang and Zhang~\cite[Proposition~A.1]{HHZ}
constructed a closed nonaspherical spin$^c$ $10$-manifold $N$
with all mod-$2$ Wu numbers zero. The stable tangent bundle of $N$ is induced by
a representation of $(\Z/2)^3$ via a map $b\colon N\to B((\Z/2)^3)$.
Since $\omega_4(N)$ and $\omega_6(N)$ lie in the image of $b^*$
and $\pair{\omega_4(N)\omega_6(N)}{[N]_2}=1$, we have $b_*[N]_2\ne0$.

For an almost flat manifold $M$, by contrast, we use the geometry
of $X$ to prove $f_*[M]_2=0$. To relate the fundamental class
to the Stiefel-Whitney numbers, equip the Lie algebra $\gL$ of $L$ with a $G$-invariant inner
product and let $\rho\colon G\to O(n)$ be the representation on
$\gL$ induced by the linear part.
By \cite[Lemma~2.4]{DF16}, the classifying map
$\varphi\colon M\to BO(n)$ of $TM$ factors up to homotopy as
\begin{equation}\label{TMclass-eq}
 M\stackrel{f}{\longrightarrow}BG\stackrel{B\rho}{\longrightarrow}BO(n).
\end{equation}
We use left actions and take diagonal quotients. Let $\omega_i(\rho)$
denote the $i$-th Stiefel-Whitney class of $EG\times_G\gL$.
For a partition $I=(i_1,\ldots,i_l)$ of $n$ write
$\omega_I=\omega_{i_1}\cdots\omega_{i_l}$. By \eqref{TMclass-eq},
\[
 \pair{\omega_I(M)}{[M]_2}=\pair{\omega_I(\rho)}{f_*[M]_2}.
\]
Thus $f_*[M]_2=0$ implies the unoriented assertion of
Theorem~\ref{thm:bounds}. We prove the following vanishing theorem.

\begin{theorem}\label{thm:holonomy}
Let a finite group $G$ act freely by affine transformations on a
positive-dimensional compact nilmanifold $X=\Lambda\backslash L$.
Suppose that the linear part of the action is faithful. Then the
classifying map $f\colon X/G\to BG$ of the covering $X\to X/G$ satisfies
\[
               f_*[X/G]_2=0\quad\text{in } H_{\dim X}(BG;\F).
\]
\end{theorem}

For the holonomy covering $q$, faithfulness follows from
$\Lambda=\ker h$, so all Stiefel-Whitney numbers of $M$ vanish.
If $M$ is oriented, the Pontryagin numbers also vanish by transfer,
since $q^*TM\cong TX$ is trivial. In Section~\ref{sec:bordism}
we first deduce Theorem~\ref{thm:bounds} from Theorem~\ref{thm:holonomy}.
We then prove Theorem~\ref{thm:holonomy} in
Sections~\ref{sec:fixed}--\ref{sec:induction}.

By \eqref{eq:sylow}, Theorem~\ref{thm:holonomy} still holds if
the kernel of the linear part has odd order. For kernels of even
order, however, the conclusion can fail. Write $C_\ell=\Z/\ell$
for the cyclic group of order $\ell$. For example, let $C_2$ act
on the circle by a half-period translation. The linear part is
trivial, yet the classifying map of the double covering sends
the mod-$2$ fundamental class to the generator of $H_1(BC_2;\F)$.

Davis and Fang~\cite[Problem~(b)]{DF16} asked whether the holonomy
map $f$ bounds. In unoriented bordism, $[M,f]=0$ if and only if
$f_*[M]_2=0$ by \eqref{TMclass-eq} and Lemma~\ref{lem:detect}.
Theorem~\ref{thm:holonomy} therefore answers the unoriented question.

\begin{corollary}\label{cor:cover}
Let $M$ be a connected almost flat manifold of dimension $n$ with
holonomy group $G$. Then $[M,f]=0$ in the unoriented bordism group
$\N_n(BG)$. Equivalently, the holonomy covering $q$ extends to a principal
$G$-covering of a compact connected smooth manifold with boundary $M$.
\end{corollary}

Forgetting $f$ recovers the unoriented part of Theorem~\ref{thm:bounds}.
For oriented $M$, however, $q$ need not extend over any oriented
filling (Theorem~\ref{thm:cyclic}).

We first consider fillings with additional structure.
Han and Huang~\cite[p.~278]{HH24} used the injectivity of the elliptic
genus on string bordism in dimension $24$ and the vanishing of
Pontryagin numbers to prove that every almost flat string
$24$-manifold bounds a string manifold.

Now suppose that $M$ carries a spin$^c$ structure $\mathfrak s$
with determinant class $c\in H^2(M;\Z)$. By \cite[Proposition~3.3]{HHZ},
$(M,\mathfrak s)$ bounds a spin$^c$ manifold if and only if
all Stiefel-Whitney numbers vanish and, in dimension $2m$,
$\pair{c^m}{[M]}=0$. The first condition follows from
Theorem~\ref{thm:bounds}. In odd dimensions we thus remove
the restrictions in \cite[Theorems~1.1 and~1.2]{HHZ}.

\begin{corollary}\label{cor:spinc}
Let $(M,\mathfrak s)$ be an almost flat spin$^c$ manifold. If
$\dim M$ is odd, then $(M,\mathfrak s)$ bounds a spin$^c$ manifold.
If $\dim M=2m$, then $(M,\mathfrak s)$ bounds a spin$^c$ manifold
if and only if $\pair{c^m}{[M]}=0$. $\qqed$
\end{corollary}

In even dimensions we can be more precise. Let $D_{\mathfrak s}^+$ be the spin$^c$
Dirac operator from positive to negative spinors and let
$\alpha\in\Omega_2^{\mathrm{Spin}^c}$ be the class of a torus with
determinant line of degree two. For $\dim M=2m$ we show in
Proposition~\ref{prop:spinc} that
\[
       [M,\mathfrak s]=\ind D_{\mathfrak s}^+\cdot\alpha^m
                    \quad\text{in }\Omega_{2m}^{\mathrm{Spin}^c}.
\]
Since a spin structure induces a spin$^c$ structure with $c=0$,
every almost flat spin manifold bounds a spin$^c$ manifold.

Davis and Fang~\cite[Problem~(a)]{DF16} asked whether one can
also find a spin filling, possibly after changing the spin structure.
For $n\not\equiv1,2\pmod 8$ the forgetful map
$\Omega_n^{\mathrm{Spin}}\to\Omega_n^{SO}$ is injective
\cite[Example~9, p.~47]{Sto68}. By Theorem~\ref{thm:bounds},
every prescribed spin structure therefore bounds in these dimensions.

Farrell and Zdravkovska~\cite{FZ83} also posed a geometric
version of the problem. They conjectured that every almost flat
manifold bounds a compact manifold whose interior admits a complete
metric of finite volume and negative sectional curvature. For flat
manifolds one might even ask for constant negative curvature.
However, Long and Reid~\cite[Theorem~1.3 and Corollary~1.4]{LR00}
used the $\eta$-invariant to exhibit flat $3$-manifolds which cannot
occur as the unique cusp cross-section of an orientable hyperbolic
$4$-manifold of finite volume.

For pinched negative curvature, Ontaneda~\cite[Theorem~A]{Ont20}
reduced the problem for almost flat manifolds to the existence
of a smooth filling. Combining his result with Theorem~\ref{thm:bounds},
we obtain the following generalization of \cite[Corollary~1.2]{DF16}
and \cite[Theorem~1.6]{HHZ}.

\begin{corollary}\label{cor:cusp}
Every almost flat manifold bounds a compact smooth manifold whose
interior admits a complete Riemannian metric of finite volume and
pinched negative sectional curvature. $\qqed$
\end{corollary}

We return to Corollary~\ref{cor:cover}. For $M$ connected and
oriented, Theorem~\ref{thm:bounds} provides an oriented filling.
If $q$ extends over such a filling as a principal
$G$-covering, then $f$ extends and the relative fundamental class yields
\[
                    f_*[M]=0\quad\text{in }H_n(BG;\Z).
\]
By Theorem~\ref{thm:holonomy}, the mod-$2$ reduction of
$f_*[M]$ vanishes. Can $f_*[M]$ nevertheless be nonzero?
If so, can the underlying $|G|$-sheeted covering still extend
over an oriented filling once we forget the $G$-action?

\begin{theorem}\label{thm:cyclic}
\textup{(i)} There is a connected almost flat spin $3$-manifold $M$
with holonomy $C_4$ for which $f_*[M]$ is the element of order two
in $H_3(BC_4;\Z)$. Even the underlying four-sheeted covering
does not extend over any oriented filling.

\textup{(ii)} Let $p$ be an odd prime. For every odd $n$ with
$p\leq n\leq 2p-3$ there is a connected almost flat spin
$n$-manifold $M$ with holonomy $C_p$ for which $f_*[M]$
generates $H_n(BC_p;\Z)=\Z/p$.

\textup{(iii)} Let $p$ be an odd prime and let $M$ range over
connected oriented almost flat manifolds with holonomy $C_p$.
The least dimension of $M$ for which no oriented filling admits
an extension of $q$ as a principal $C_p$-covering is $p$. For the
underlying $p$-sheeted covering the least such dimension is $2p-3$.

For $n\leq2p-3$, the principal $C_p$-covering extends over some
oriented filling if and only if $f_*[M]=0$. The underlying
$p$-sheeted covering always extends over some oriented filling
for $n<2p-3$. For $n=2p-3$ the same criterion $f_*[M]=0$ is
necessary and sufficient for both extensions.
\end{theorem}

Part (ii) shows that the analogue of Theorem~\ref{thm:holonomy}
fails at every odd prime. Indeed, by the coefficient exact sequence, reduction
modulo $p$ is injective on $H_n(BC_p;\Z)=\Z/p$. Thus $f_*[M]_p\ne0$,
where $[M]_p$ is the mod-$p$ fundamental class. By
Lemma~\ref{lem:primebound}, $f_*[M]_p\ne0$ requires $n\geq p$
for any holonomy group.

The two least dimensions in (iii) coincide for $p=3$.
For $p\geq5$ and $n<2p-3$, the examples in (ii) distinguish
the two problems. The underlying $p$-sheeted covering extends
over some oriented filling, whereas the principal $C_p$-covering
extends over none.

The examples also have a consequence for spin bordism.
For every spin structure $\mathfrak t$ on a manifold $M$ in (i) or (ii),
\[
 [M,\mathfrak t,f]-[M,\mathfrak t,*]\ne0
              \quad\text{in }\widetilde\Omega_n^{\mathrm{Spin}}(BG).
\]
Here $*$ denotes a constant map and the tilde denotes reduced
bordism. Indeed, the difference maps to $f_*[M]\ne0$ in
$H_n(BG;\Z)$ and to zero on forgetting the map to $BG$.
For flat spin manifolds with holonomy $C_p$, in contrast,
Gilkey, Miatello and Podest\'a~\cite[Theorem~1.2]{GMP10} proved
that the corresponding difference vanishes.

\medskip
\noindent{\bf Idea of the proof and organization of the paper.}
In Section~\ref{sec:bordism} we deduce Theorem~\ref{thm:bounds}
from Theorem~\ref{thm:holonomy}. We first apply Lemma~\ref{lem:detect}
to obtain Corollary~\ref{cor:cover}, then forget $f$ and, in the
oriented case, apply Wall's criterion. Corollaries~\ref{cor:spinc}
and~\ref{cor:cusp} follow as above. We also compute
$[M,\mathfrak s]$ by the Dirac index in Proposition~\ref{prop:spinc}.

The proof of Theorem~\ref{thm:holonomy} occupies
Sections~\ref{sec:fixed}--\ref{sec:induction}. In view of
\eqref{eq:sylow} we may assume that $G$ is a $2$-group. Following
Davis and Fang~\cite[Lemma~2.2(ii)]{DF16}, we choose a central
translation $\sigma_0$ of order two commuting with $G$.
Although $\sigma_0$ acts freely on $X$, the induced involution
on $M=X/G$ may have fixed points. Each lift $y$ of a fixed point
satisfies $\sigma_0 y=ay$ for a unique nonidentity involution $a\in G$.
In the case treated by Davis and Fang, $a$ is independent of $y$.
In general, however, several conjugacy classes may occur. Since
replacing $y$ by $gy$ replaces $a$ by $gag^{-1}$, we are led to
consider the action of $C_G(a)$, the centralizer of $a$, on
$\Fix_X(a\sigma_0)$.

To account for all the conjugacy classes, we prove a fixed point
formula for coverings in Section~\ref{sec:fixed}. Let a finite
group $H$ act smoothly and freely on a
closed manifold $Y$. Denote by $z_H(Y)\in H_*(BH;\F)$ the image
of $[Y/H]_2$ under the classifying map of $Y\to Y/H$.
In particular, $z_G(X)=f_*[M]_2$. We set $z_H(\varnothing)=0$.
Let $\sigma$ be a smooth involution on $Y$ commuting with $H$.
For $a\in H$ with $a^2=1$,
write $D_a=\Fix_Y(a\sigma)$ and $H_a=C_H(a)$.
Suppose $TY\cong Y\times V$ equivariantly for a real
$H\times C_2$-representation $V$, with $C_2$ acting on $Y$ by
$\sigma$. If $D_1$ is empty or has positive
codimension, Corollary~\ref{cor:fixed} gives
\[
 z_{H_a}(D_a)=0\text{ for all involutions }a\ne1
       \quad\Longrightarrow\quad z_H(Y)=z_H(D_1)=0 .
\]

In Proposition~\ref{prop:bord}
we remove tubes about $D_a\times\{0\}$ from $Y\times[-1,1]$ and
divide by $H$ and the involution $(y,t)\mapsto(\sigma y,-t)$.
The resulting bordism over $BH\times\R P^\infty$ records the
$H$-covering and a double covering given on each projective
boundary by the tautological line. We then compute the K\"unneth
components over $BH_a\times\R P^\infty$ before extending the
structure group (Proposition~\ref{prop:vanish}). Since the normal
bundle of $D_a/H_a$ in $Y/H$
comes from the negative eigenspace of $a\sigma$ on $V$,
$z_{H_a}(D_a)=0$ eliminates the whole contribution of $a$.
Comparing degrees in \eqref{eq:two} now yields
Corollary~\ref{cor:fixed}. In Subsection~\ref{subsec:total} we
also treat the total Stiefel-Whitney class
(Proposition~\ref{prop:cover}) and give an index proof of the
second equality in \eqref{eq:fiber}.

Corollary~\ref{cor:fixed} has two uses. Since $\sigma_0$ acts
trivially on $\gL$ in the left invariant frame, the first conclusion
reduces $z_G(X)=0$ to proving $z_H(E)=0$ for
$E=\Fix_X(d\sigma_0)\ne\varnothing$ and $H=C_G(d)$, where
$d\in G$ is a nonidentity involution. To use the second conclusion,
we realize $E$ as the fixed point set of another involution.

For $x\in E$, $T_xE=\gP=\gL^d$ is the fixed subalgebra of $d$.
In Section~\ref{sec:directions} we use the lower central series
to choose a nonzero $H$-invariant subspace $W$ of $\gL$ with
\[
      d|_W=-1,\quad [W,\gP]=0,\quad [W,W]\subseteq\gP .
\]
Write $xb$ for right translation of $x\in X$ by $b\in L$.
We would like to interchange $x\exp w$ and $x\exp(-w)$ for
$x\in E$ and $w\in W$. Since $x\exp w$ need not determine
$x$ and $w$, in Section~\ref{sec:reflection} we work with pairs
\[
 Y=\{(x\exp w,x\exp(-w)):x\in E,\quad w\in W\}\subset X\times X .
\]
The bracket relations make $\gP\oplus W$ a Lie subalgebra even
if $[W,W]\ne0$. Let $\gA$ be the graph of $d|_{\gP\oplus W}$.
In Lemma~\ref{lem:diagonal} we show that $Y$ is a finite union of
compact $\exp\gA$-orbits. Let $H$ act diagonally and let $\sigma$
interchange the factors. The first projection $\gA\to\gP\oplus W$
identifies $TY$ with $Y\times(\gP\oplus W)$, with $\sigma$ acting
by $d$. The fixed point set $D_1=\Delta E$ has codimension $\dim W>0$.

For $a\ne1$, the first projection identifies
each nonempty $D_a=Y\cap\operatorname{graph}(a)$ with a
$C_H(a)$-invariant submanifold $E'$ of $X$. By the second
conclusion of Corollary~\ref{cor:fixed}, it remains to show that
$z_{C_H(a)}(E')=0$ for every such $a$. To repeat the construction,
we formulate three hypotheses in Theorem~\ref{thm:criterion}
ensuring the bracket relations, compactness of the orbits and
$D_1=\Delta E$. We verify the hypotheses for $E$ in
Lemma~\ref{lem:initial} and for $E'$ in Lemma~\ref{lem:return}.

The key to the induction in Section~\ref{sec:induction} is
Lemma~\ref{lem:successive}. Indeed, suppose that $H,E,d$ give
a counterexample to Theorem~\ref{thm:criterion} with $|H|$ minimal.
Since $z_H(E)\ne0$, some $a\ne1$ satisfies $z_{C_H(a)}(E')\ne0$.
Minimality forces $C_H(a)=H$, so we can repeat the construction
with $E',a$ in place of $E,d$. The difficulty is that $E'$ may
have the same dimension as $E$.

We therefore keep track of the successive central involutions
$d_1=d,d_2,\ldots$ and the subspaces $W_i$ chosen for $d_i$.
By construction $d_i$ acts by $-1$ on $W_i$. In
Lemma~\ref{lem:successive} we show that $d_k$ fixes $W_i$ pointwise
for $k>i$. Otherwise, for some $j<k$ a product of the involutions
acts by $-1$ on $W_j,\ldots,W_{k-1}$. The corresponding
displacements commute. On the resulting orbit
the product sends some $x$ to $x\exp v$ and acts by $-1$ on $v$.
Thus $x\exp(v/2)$ is fixed, contrary to freeness. Writing $+1,-1$
as $0,1\in\F$ gives a triangular matrix with diagonal entries one.
Hence the $d_i$ are linearly independent in the finite $\F$-vector
space of elements of order at most two in the center of $H$,
a contradiction. Finally, we apply Theorem~\ref{thm:criterion}
to the initial fixed point sets and invoke Corollary~\ref{cor:fixed}
to conclude the proof of Theorem~\ref{thm:holonomy}.

We turn in Sections~\ref{sec:example} and~\ref{sec:forget} to
the two dimension bounds in Theorem~\ref{thm:cyclic}. The first
comes from the rational representation of $C_p$ on the successive
quotients of the lower central series (Lemma~\ref{lem:primebound}).
To attain both bounds we take a circle bundle $X$ over a torus.
For $C_4$ we compute $f_*[M]$ by Poincar\'e duality. For $C_p$
we extend the action to the disk
bundle and remove tubes about the fixed tori. On each new boundary
component of the quotient, a transverse section reduces the calculation
to oriented circles (Lemma~\ref{lem:lens}).

The second bound arises when we forget the group action.
In Section~\ref{sec:forget} we return to \eqref{TMclass-eq}.
By Theorem~\ref{thm:bounds} and the criterion of Conner and Floyd
\cite[(34.5)]{CF64}, $f_*[M]$ detects the oriented bordism class
of $f$ for $G=C_p$ and $n\leq2p-3$. We then pass from $C_p$ to
the symmetric group $S_p$ by the regular representation. Every
automorphism of $C_p$ is induced by conjugation in $S_p$.
Summing over the automorphisms yields vanishing in reduced oriented
bordism below dimension $2p-3$ (Proposition~\ref{prop:forget}).
In dimension $2p-3$, and for $C_4$ in dimension three, a Chern
class of the permutation bundle detects $f_*[M]$
(Lemma~\ref{lem:permutation}).

\bigskip

\noindent{\bf Acknowledgements.}
The authors would like to thank Fuquan Fang and Weiping Zhang for
helpful discussions and comments.

Fei Han was partially supported by the National University of Singapore
under Grant AcRF \mbox{A-8000451-00-00}. 
Ruizhi Huang was supported in
part by the National Natural Science Foundation of China (Grant Nos.~12331003 and 12288201), the National Key R\&D Program of China
(2021YFA1002300) and the Youth Innovation Promotion Association of the
Chinese Academy of Sciences. 
Kefeng Liu was partially supported by the
National Key R\&D Program of China (Grant No.~2024YFA1013201), the
Natural Science Foundation of Chongqing (Grant No.~CSTB2024NSCQ-LZX0040)
and the Special Project of Chongqing Municipal Science and Technology
Bureau (Grant No.~2025CCZ015).
Chao Qian was partially supported by the NSFC (No.~12371048). 
Zizhou Tang was partially supported by the NSFC (No.~12526205) and the Nankai Zhide Foundation.
Xueyuan Wan was supported by the National Key R\&D Program of China (Grant No.~2024YFA1013200) and the National Natural Science Foundation of China (Grant No.~12671100).

\medskip

\noindent{\bf Use of artificial intelligence.}
The authors used generative AI tools to assist in developing mathematical results and proofs and in drafting the manuscript. They take full responsibility for its content and final form.

\section{The holonomy covering and bordism}\label{sec:bordism}

Assuming Theorem~\ref{thm:holonomy}, we first deduce
Corollary~\ref{cor:cover} and Theorem~\ref{thm:bounds}.
We also reduce Theorem~\ref{thm:holonomy} to $2$-groups and
compute the spin$^c$ bordism class in even dimensions.

\subsection{Bordism of maps}
In Sections~\ref{sec:bordism}--\ref{sec:induction}, homology and
cohomology have coefficients in $\F$ unless otherwise specified.
For a real vector
bundle $V$ write $\wt(V)=1+\sum_{i\geq1}\omega_i(V)$ for the total
Stiefel-Whitney class. If $V$ is a representation, we use the same
notation for the associated bundle over the classifying space.
Given $I=(i_1,\ldots,i_l)$ with $i_j>0$, write $|I|=\sum_j i_j$
and $\omega_I(N)=\prod_j\omega_{i_j}(TN)$, allowing the empty product.

A map $b\colon N\to K$ from a closed smooth $m$-manifold represents
a class $[N,b]\in\N_m(K)$ in unoriented bordism. The
\emph{Stiefel-Whitney numbers of $b$} are
\[
 \pair{b^*u\;\omega_I(N)}{[N]_2},\quad
        u\in H^{m-|I|}(K),\quad |I|\leq m .
\]
When the Stiefel-Whitney classes of $N$ come from $K$, the
bordism criterion of Conner and Floyd~\cite[Theorem~17.2]{CF64}
takes a particularly simple form.

\begin{lemma}\label{lem:detect}
Let $b\colon N\to K$ be a map from a closed smooth $m$-manifold to a
CW complex. If $\omega_i(N)\in\operatorname{Im} b^*$ for all $i$, then
\[
         [N,b]=0\quad\text{in }\N_m(K)
             \quad\Longleftrightarrow\quad b_*[N]_2=0 .
\]
\end{lemma}
\begin{proof}
A null-bordism gives $b_*[N]_2=0$ by the relative fundamental
class. Conversely, suppose $b_*[N]_2=0$. Choose a finite subcomplex
$K_0\subseteq K$ containing both $b(N)$ and the support of a
singular chain bounding the image of a fundamental cycle. Such a
$K_0$ exists by compactness. The induced map $b_0\colon N\to K_0$
satisfies $(b_0)_*[N]_2=0$. Restricting the lifts of the
$\omega_i(N)$ to $K_0$, we get $\omega_I(N)=b_0^*v_I$ for some
$v_I\in H^{|I|}(K_0)$. Hence for every $u\in H^{m-|I|}(K_0)$,
\[
       \pair{b_0^*u\;\omega_I(N)}{[N]_2}
             =\pair{uv_I}{(b_0)_*[N]_2}=0 .
\]
By \cite[Theorem~17.2]{CF64}, $[N,b_0]=0$. Hence $[N,b]=0$ by inclusion.
\end{proof}

\subsection{Deduction of Theorem~\ref*{thm:bounds} from Theorem~\ref*{thm:holonomy}}
To apply Lemma~\ref{lem:detect}, we recall how the tangent bundle
of the quotient is obtained from the linear part of the action.
Let a finite group $G$ act freely by affine transformations on
a compact nilmanifold $X=\Lambda\backslash L$ of dimension $n>0$.
For the moment we allow the linear part to have a kernel. Write
$M=X/G$ and let $f\colon M\to BG$ classify $X\to M$. An affine lift
$p\mapsto bA(p)$ of $g\in G$ to $L$ is unique up to left
translation by an element of $\Lambda$. Thus $A\in\Aut(L)$ depends
only on $g$. We also write $g$ for $A$ and for the differential
of $A$ at the identity on $\gL$.
The exponential map $\exp\colon\gL\to L$ is a diffeomorphism
with inverse $\log$, since $L$ is simply connected and nilpotent.
For $x\in X$, $b'\in L$ and $v\in\gL$, we have
\begin{equation}\label{eq:aff}
     g(xb')=(gx)g(b'),\quad g(x\exp v)=(gx)\exp(gv).
\end{equation}
Hence $v\mapsto\left.\frac{d}{dt}\right|_{t=0}x\exp(tv)$
identifies $\gL$ with $T_xX$ and gives a $G$-equivariant
trivialization $X\times\gL\cong TX$. As in \cite[Lemma~2.4]{DF16},
\[
                   TM\cong X\times_G\gL .
\]
In particular, $\varphi\simeq B\rho\circ f$ as in \eqref{TMclass-eq}.
If $M$ is oriented, $G$ preserves the lifted orientation on $X$,
so $\rho$ takes values in $SO(n)$, as in \cite[Lemma~5.1]{HHZ}.

Let $\iota\colon P\hookrightarrow G$ be the inclusion of a Sylow
$2$-subgroup. Set $M_P=X/P$ and $BP=EG/P$. A $G$-equivariant
map $X\to EG$ induces a commutative diagram
\[
\begin{tikzcd}
 M_P \arrow[r,"f_P"] \arrow[d,"\pi"'] & BP\arrow[d,"B\iota"]\\
 M\arrow[r,"f"'] & BG
\end{tikzcd}
\]
where $f_P$ classifies $X\to M_P$ and the covering $\pi$ has
odd degree $[G:P]$. Hence
\begin{equation}\label{eq:sylow}
        f_*[M]_2=f_*\pi_*[M_P]_2=(B\iota)_*(f_P)_*[M_P]_2 .
\end{equation}
Consequently it suffices to prove Theorem~\ref{thm:holonomy}
for $2$-groups. In fact, even if the linear part has a kernel
of odd order, its restriction to $P$ is faithful.

\begin{proof}[Proof of Corollary~\ref{cor:cover} and Theorem~\ref{thm:bounds}]
Assume Theorem~\ref{thm:holonomy}. For connected $M$ take
$M=\Gamma\backslash L$ as in the introduction, with $G=1$ for
the circle. The linear part of $G=\Gamma/(\Gamma\cap L)$ is faithful.
Since $\omega_i(M)=f^*\omega_i(\rho)$, Theorem~\ref{thm:holonomy}
and Lemma~\ref{lem:detect} give $[M,f]=0$. Let $W$ be the
component of a null-bordism of $f$ containing $M$. Pulling back
$EG\to BG$ to $W$ and lifting charts gives a smooth principal
$G$-covering extending $q$. Conversely, the classifying
map of any such extension gives a null-bordism of $f$.

Forgetting $f$ shows that $M$ bounds. Hence all Stiefel-Whitney
numbers of $M$ vanish. For $i>0$, write $p_i(M)=p_i(TM)\in H^{4i}(M;\Z)$.
Since $q^*TM\cong TX$ is trivial, transfer gives
\[
            |G|p_i(M)=\operatorname{Tr}(q^*p_i(M))
                     =\operatorname{Tr}(p_i(X))=0.
\]
Thus every Pontryagin class of positive degree is torsion. If $M$
is oriented, all Pontryagin numbers vanish, so $M$ bounds with the
given orientation by Wall's criterion~\cite[Corollary~1 to Theorem~2]{Wal60}.
For disconnected $M$ we take the disjoint union of the fillings.
\end{proof}

\subsection{The spin\texorpdfstring{$^c$}{c} bordism class}
We next refine Corollary~\ref{cor:spinc} in even dimensions.
Recall that $\alpha\in\Omega_2^{\mathrm{Spin}^c}$ is represented
by $T^2$ with a spin structure twisted by a line bundle of degree
one. The determinant class is $2u$, where $u\in H^2(T^2;\Z)$
satisfies $\pair{u}{[T^2]}=1$.

\begin{proposition}\label{prop:spinc}
If $(M,\mathfrak s)$ is a $2m$-dimensional almost flat spin$^c$ manifold,
then
\[
 [M,\mathfrak s]=\ind D_{\mathfrak s}^+\cdot\alpha^m
           \quad\text{in }\Omega_{2m}^{\mathrm{Spin}^c}.
\]
\end{proposition}
\begin{proof}
By the Atiyah-Singer index theorem, as in \cite[Lemma~3.5]{HHZ},
\[
 \ind D_{\mathfrak s}^+
  =\pair{e^{c/2}\widehat A(TM)}{[M]}
  =\frac{\pair{c^m}{[M]}}{2^m m!},
\]
since the positive degree rational Pontryagin classes vanish.
On $(T^2)^m$ the determinant class is $2\sum_i u_i$, where
$u_i$ is the pullback of $u$ from the $i$-th factor.
Thus $\pair{(2\sum_i u_i)^m}{[(T^2)^m]}=2^m m!$ since $u_i^2=0$.

By Theorem~\ref{thm:bounds}, the Stiefel-Whitney numbers vanish
on both $M$ and $(T^2)^m$. Moreover, any product of powers of
the determinant class and Pontryagin classes has zero evaluation
if a Pontryagin class of positive degree occurs.
It remains only to compare the $c^m$ numbers. The two evaluations
above complete the proof by \cite[Lemma~3.1]{HHZ}.
\end{proof}

\section{A fixed point formula for coverings}\label{sec:fixed}

We begin the proof of Theorem~\ref{thm:holonomy} with a fixed point formula.
Let a finite group $H$ act smoothly and freely on a closed
$m$-manifold $Y$. Write $p\colon Y\to B=Y/H$ for the quotient
covering and $f_Y\colon B\to BH$ for its classifying map. Recall that
\[
                  z_H(Y)=(f_Y)_*[B]_2\in H_m(BH).
\]
For a fixed point set of varying dimension we sum the fundamental
classes of the components of the quotient and set $z_H(\varnothing)=0$.
Given a smooth involution $\sigma$ on $Y$ commuting with $H$,
we compare $z_H(Y)$ and $z_H(\Fix_Y(\sigma))$ by a single
bordism. A double covering of the bordism allows us to
recover the two classes in different degrees.

\subsection{A bordism over \texorpdfstring{$BH\times\R P^\infty$}{BH and real projective space}}

We first describe the fixed points on the quotient. Let $\tau$
be the involution induced by $\sigma$ on $B$, possibly the identity,
and write $B^\tau=\Fix_B(\tau)$. For each $a\in H$ with $a^2=1$,
including $a=1$, let
\[
 D_a=\Fix_Y(a\sigma),\quad H_a=C_H(a),\quad F_a=D_a/H_a .
\]
If $p(y)\in B^\tau$, freeness gives a unique $a\in H$ such that
$\sigma y=ay$. Then $y=\sigma^2 y=a^2y$, so $a^2=1$. Replacing $y$
by $hy$ replaces $a$ by $hah^{-1}$. In a local section of $p$ over
$B^\tau$, the element $a$ is locally constant. Two lifts with the
same $a$ differ by an element of $H_a$. Hence $p$ identifies $F_a$
diffeomorphically with a union of components of $B^\tau$, and
\begin{equation}\label{eq:decompose}
              B^\tau=\coprod_{[a],\;a^2=1} F_a ,
\end{equation}
where we take one representative of each conjugacy class.
In \cite[Remark~2.3]{DF16} the involution on the covering space
acts freely. Here $\sigma$ may have fixed points, giving the term $F_1$.

For each $a$ in \eqref{eq:decompose}, let $f_{D_a}\colon F_a\to BH_a$ classify
$D_a\to F_a$. Denote by $\nu_a$ the normal bundle of $F_a$ in $B$.
For a real vector bundle $V$, let $P(V)$ and $S(V)$ be the bundles
of lines and unit vectors in $V$, respectively. We write
\[
 \pi_a\colon P_a=P(\nu_a\oplus\R)\longrightarrow F_a,\quad
 \ell_a\colon P_a\longrightarrow\R P^\infty
\]
for the projection and the classifying map of the tautological
line $\gamma_a$ over $P_a$. Here $\R$ denotes a trivial real line
bundle. The normal rank may vary from one component to another.

Identify $BC_2$ with $\R P^\infty$. Since $a\in Z(H_a)$, we have
an injective homomorphism
\begin{equation}\label{eq:inner}
 j_a\colon H_a\times C_2\longrightarrow H\times C_2,\quad
              (h,\epsilon)\longmapsto(ha^\epsilon,\epsilon).
\end{equation}
In particular $j_1$ is the identity. The homomorphisms $j_a$
allow us to compare all the boundary coverings over the same space.

\begin{proposition}\label{prop:bord}
In $\N_m(BH\times\R P^\infty)$ we have
\begin{equation}\label{eq:bord}
 [B,(f_Y,*)]=\sum_{[a],\;a^2=1}
      (Bj_a)_*[P_a,(f_{D_a}\pi_a,\ell_a)],
\end{equation}
where $*$ denotes a constant map and $(Bj_a)_*$ denotes composition
with $Bj_a$. Terms with $D_a=\varnothing$
are understood to be zero.
\end{proposition}
\begin{proof}
We use the cylinder construction in the proof of
\cite[Lemma~2.5]{DF16} before taking the quotient by $H$.
Let $H\times C_2$ act on $Y\times[-1,1]$ by
\[
        (h,\epsilon)(y,t)=(h\sigma^\epsilon y,(-1)^\epsilon t).
\]
Since $H$ acts freely, a nontrivial stabilizer is generated by a
unique element $(a,1)$ with $a^2=1$. The fixed point set of $(a,1)$
is $D_a\times\{0\}$, and the $D_a$ are pairwise disjoint.

Choose an invariant product metric on the cylinder. Remove disjoint
open tubes of the same small radius about all $D_a\times\{0\}$.
The action on the complement is free. On the outer boundary
$(y,\epsilon)\mapsto(\sigma^\epsilon y,(-1)^\epsilon)$ identifies
the covering with $Y\times C_2\to B$, giving the left hand side of
\eqref{eq:bord}.

For $D_a\ne\varnothing$, the subgroup preserving $D_a\times\{0\}$
is the image of $j_a$ in \eqref{eq:inner}, since $(h,\epsilon)$
sends $D_a$ to $D_{hah^{-1}}$. As $p$ is a local isometry for
the quotient metric, $dp\oplus1$ identifies the normal bundle of
$D_a\times\{0\}$ with the pullback of $\nu_a\oplus\R$ to $D_a$.
The tube boundary is therefore
\[
                  D_a\times_{F_a}S(\nu_a\oplus\R).
\]
The element $j_a(h,0)=(h,0)$ acts on the first factor.
The element $j_a(1,1)=(a,1)$ fixes $D_a$ pointwise and acts by
$-1$ on the normal bundle. Hence the quotient of the tube boundary
by $\operatorname{Im}j_a$ is $P_a$. As an $H_a\times C_2$-covering
of $P_a$, the tube boundary is the fiber product of $\pi_a^*D_a$
and $S(\gamma_a)$. The union of the tube boundaries for all conjugates
of $a$ is obtained by extending the structure group along $j_a$,
giving the summand indexed by $[a]$ in \eqref{eq:bord}.
\end{proof}

\subsection{The fundamental classes of \texorpdfstring{$B$ and $F_1$}{B and F1}}

To extract the fundamental classes from \eqref{eq:bord}, we
integrate over the fibers of the projective bundles $P_a$.
Let $\nu$ be a real vector bundle of rank $r$ over a closed smooth
manifold $F$ and let $\pi\colon P=P(\nu\oplus\R)\to F$ be the
projection. Denote by $\lambda$ the tautological line on $P$,
by $T_\pi$ the vertical tangent bundle and by $\pi_!$ integration
along the fiber. We shall use the identities
\begin{equation}\label{eq:fiber}
 \pi_!\left(\frac{1}{\wt(\lambda)}\right)=\frac{1}{\wt(\nu)},\quad
 \pi_!\left(\frac{\wt(T_\pi)}{\wt(\lambda)}\right)=1 .
\end{equation}
The inverses are finite sums by dimension. For the quotient bundle
$\zeta=\pi^*(\nu\oplus\R)/\lambda$ we have
$T_\pi\cong\lambda^*\otimes\zeta$. Since $\lambda^*\cong\lambda$,
$T_\pi\oplus\R\cong\lambda\otimes\pi^*(\nu\oplus\R)$, so
\[
 \wt(\zeta)=\frac{\pi^*\wt(\nu)}{\wt(\lambda)},\quad
 \wt(\lambda\otimes\pi^*\nu)=\frac{\wt(T_\pi)}{\wt(\lambda)} .
\]
Both bundles have rank $r$. On a fiber $\R P^r$ the total classes
restrict to $(1+\xi)^{-1}$ and $(1+\xi)^r$, respectively, where
$\xi$ is the restriction of $\omega_1(\lambda)$. In each case only
the degree $r$ term $\xi^r$ contributes to the fiber integral.
Both integrals are one, also for $r=0$. The projection formula
now gives \eqref{eq:fiber}.

To compare all K\"unneth components at once, let $\xi$ be the
generator of $H^1(\R P^\infty)$ and $\operatorname{pr}_i$ the two
projections of $K\times\R P^\infty$. Define
\[
 R_K(v)=\sum_{j\geq0}(\operatorname{pr}_1)_*
       \big((\operatorname{pr}_2^*\xi)^j\cap v\big),
      \quad v\in H_*(K\times\R P^\infty).
\]
The $j$-th summand is the coefficient of $[\R P^j]_2$ in the
K\"unneth decomposition of $v$. Thus $R_K$ restricts to an
isomorphism $H_m(K\times\R P^\infty)\to\bigoplus_{j=0}^m H_{m-j}(K)$.
For a map $(b,\ell)\colon N\to K\times\R P^\infty$ with $\ell$
classifying a line bundle $\gamma$ over a closed manifold $N$,
the projection formula gives
\[
 R_K\big((b,\ell)_*v\big)
     =b_*\big(\wt(\gamma)^{-1}\cap v\big),\quad v\in H_*(N),
\]
since $\ell^*\xi=\omega_1(\gamma)$. We can now isolate the
contribution of $F_1$ in \eqref{eq:bord}.

\begin{proposition}\label{prop:vanish}
For every $a\ne1$ in \eqref{eq:decompose} with $D_a\ne\varnothing$,
suppose that
\[
       z_{H_a}(D_a)=0,\quad
       \omega_i(\nu_a)\in\operatorname{Im} f_{D_a}^*
                                      \quad\text{for all }i .
\]
Then
\begin{equation}\label{eq:two}
 z_H(Y)=(f_{D_1})_*\big(\wt(\nu_1)^{-1}\cap[F_1]_2\big)
                                      \quad\text{in }H_*(BH).
\end{equation}
In particular, if every component of $D_1$ has positive codimension
in $Y$, then $z_H(Y)=0$. If all components have the same positive
codimension, then also $z_H(D_1)=0$.
\end{proposition}
\begin{proof}
By \eqref{eq:fiber} and the projection formula on each component
of $F_a$,
\[
 R_{BH_a}\big((f_{D_a}\pi_a,\ell_a)_*[P_a]_2\big)
       =(f_{D_a})_*\big(\wt(\nu_a)^{-1}\cap[F_a]_2\big).
\]
For $a\ne1$, $\wt(\nu_a)^{-1}$ is a polynomial in the
$\omega_i(\nu_a)$, so $\wt(\nu_a)^{-1}=f_{D_a}^*u$ for some
$u\in H^*(BH_a)$. The right hand side is $u\cap z_{H_a}(D_a)=0$.
Although the dimensions of the components of $F_a$ may differ,
$P_a$ has pure dimension $m$. Injectivity of $R_{BH_a}$ in degree
$m$ gives
\[
      (f_{D_a}\pi_a,\ell_a)_*[P_a]_2=0
                   \quad\text{in }H_m(BH_a\times\R P^\infty)
\]
before applying $(Bj_a)_*$. Since $j_1$ is the identity and the
line on $B$ is trivial, applying $R_{BH}$ to the fundamental
classes in \eqref{eq:bord} gives \eqref{eq:two}.

If $D_1$ has no component of dimension $m$, the right hand side
of \eqref{eq:two} has no term in degree $m$, so $z_H(Y)=0$.
For common codimension $r>0$ the term of degree $m-r$ on the
right is $z_H(D_1)$, which must also vanish.
\end{proof}

The common codimension hypothesis is essential for the conclusion
$z_H(D_1)=0$. For instance, let $H$ be trivial and let
$\sigma[x,y,z]=[x,y,-z]$ on $\R P^2$. Then $D_1$ is the union of
$\R P^1$ and a point, so $z_H(D_1)=1$ in $H_0(BH)$. The normal
line of $\R P^1$ is tautological. Hence the term
$\pair{\omega_1(\nu_1|_{\R P^1})}{[\R P^1]_2}=1$ cancels the
contribution of the isolated point in degree zero in \eqref{eq:two}.

In our applications an equivariant trivialization of $TY$ ensures
that each nonempty $D_a$ has pure dimension and determines its
normal bundle.

\begin{corollary}\label{cor:fixed}
Suppose $TY\cong Y\times V$ equivariantly for a real
$H\times C_2$-representation $V$, where the generator of $C_2$ acts
on $Y$ by $\sigma$. Suppose $D_1$ is empty or has positive codimension
in $Y$. If $z_{H_a}(D_a)=0$ for every nonidentity involution $a\in H$, then
\[
                         z_H(Y)=z_H(D_1)=0 .
\]
\end{corollary}
\begin{proof}
Let $V_a^+$ and $V_a^-$ be the $+1$ and $-1$ eigenspaces of
$(a,1)$ on $V$. Both are $H_a$-invariant. Along $D_a$ the
equivariant trivialization of $TY$ identifies the tangent and
normal spaces of $D_a$ with $V_a^+$ and $V_a^-$, respectively.
Passing to the quotient gives
\begin{equation}\label{eq:normal}
 TF_a\cong D_a\times_{H_a}V_a^+,\quad
 \nu_a\cong D_a\times_{H_a}V_a^- .
\end{equation}
Thus each nonempty $D_a$ has dimension $\dim V_a^+$ and
$\omega_i(\nu_a)=f_{D_a}^*\omega_i(V_a^-)$. Apply
Proposition~\ref{prop:vanish}.
\end{proof}

\subsection{The total Stiefel-Whitney class and the de Rham index}\label{subsec:total}

Corollary~\ref{cor:fixed} suffices for Theorem~\ref{thm:holonomy}.
The second identity in \eqref{eq:fiber} also lets us compare total
Stiefel-Whitney homology classes when the fixed components have
different dimensions.
For a map $b\colon N\to K$ from a closed smooth manifold write
\[
             \mathcal C_K(N,b)=b_*(\wt(TN)\cap[N]_2),
\]
summing over components. Since $TW|_{\partial W}\cong T\partial W\oplus\R$
for a bordism $W$ over $K$, the boundary formula for cap products
applied to $[W,\partial W]_2$ shows that $\mathcal C_K(N,b)$
depends only on $[N,b]$.
For a line bundle $\lambda$ on $N$ classified by $\ell$, we have
\begin{equation}\label{eq:normalized}
 R_K\big(\mathcal C_{K\times\R P^\infty}(N,(b,\ell))\big)
         =b_*\left(\frac{\wt(TN)}{\wt(\lambda)}\cap[N]_2\right).
\end{equation}
Here we use only the linearity of $R_K$, since injectivity may
fail in mixed degrees. For instance, when $K$ is a point, $R_K$
sends both $[\R P^0]_2$ and $[\R P^1]_2$ to $1$.

\begin{proposition}\label{prop:cover}
For each $a\ne1$ in \eqref{eq:decompose}, suppose that the principal
$H_a$-covering $D_a\to F_a$ and $\nu_a$ extend over a common
filling of $F_a$, separately for each normal rank. Then, with no
dimension restriction on the components of $F_1$,
\begin{equation}\label{eq:coverC}
            \mathcal C_{BH}(B,f_Y)=\mathcal C_{BH}(F_1,f_{D_1}).
\end{equation}
\end{proposition}
\begin{proof}
For $a\ne1$, projectivizing the extension of $\nu_a$ with a
trivial line added gives a filling of $P_a$ over
$BH_a\times\R P^\infty$, since both $f_{D_a}$ and the tautological
line extend. Thus only the term with $a=1$ remains in
\eqref{eq:bord}. Applying \eqref{eq:normalized} gives
\[
       \mathcal C_{BH}(B,f_Y)
          =(f_{D_1}\pi_1)_*\left(\frac{\wt(TP_1)}{\wt(\gamma_1)}
                                               \cap[P_1]_2\right),
\]
with zero on the right if $D_1=\varnothing$.
For $\pi\colon P=P(\nu\oplus\R)\to F$, we have
$TP\cong T_\pi\oplus\pi^*TF$. Hence the second equality in
\eqref{eq:fiber} gives
\begin{equation}\label{eq:vertical}
       \pi_*\left(\frac{\wt(TP)}{\wt(\lambda)}\cap[P]_2\right)
                  =\wt(TF)\cap[F]_2 .
\end{equation}
Applying \eqref{eq:vertical} on each component of $F_1$
proves \eqref{eq:coverC}.
\end{proof}

Alternatively, suppose that the hypotheses of
Proposition~\ref{prop:vanish} hold and that $\wt(TB)=f_Y^*v$
for some $v\in H^*(BH)$. We can then deduce \eqref{eq:coverC}
directly from \eqref{eq:two}. Since $p^{-1}(F_1)=D_1$, the
restriction of $f_Y$ to $F_1$ classifies $D_1\to F_1$. Capping
\eqref{eq:two} with $v$
gives
\[
 \mathcal C_{BH}(B,f_Y)
   =(f_{D_1})_*\left(\frac{\wt(TB|_{F_1})}{\wt(\nu_1)}\cap[F_1]_2\right)
   =\mathcal C_{BH}(F_1,f_{D_1}).
\]
In particular, under the hypotheses of Corollary~\ref{cor:fixed}
we may take $v=\wt(V|_H)$. Proposition~\ref{prop:cover} also applies.
For $a\ne1$, \eqref{eq:normal} and $z_{H_a}(D_a)=0$ give
$[F_a,f_{D_a}]=0$ by Lemma~\ref{lem:detect}. Over a null-bordism
of $f_{D_a}$ the bundle associated to $V_a^-$ extends $\nu_a$.

For a smooth involution $\tau$ on a closed smooth manifold $N$,
write $N^\tau=\Fix_N(\tau)$. If $b\colon N\to K$ satisfies $b\tau=b$,
the cylinder construction for the trivial group and \eqref{eq:vertical} give
\begin{equation}\label{eq:invariant}
                  \mathcal C_K(N,b)=\mathcal C_K(N^\tau,b|_{N^\tau}).
\end{equation}
Indeed, $(y,t)\mapsto b(y)$ descends to the cylinder quotient.
On the projective boundary, radial contraction gives a homotopy to
the projection onto $N^\tau$ followed by $b|_{N^\tau}$.
For $N$ and $\tau$ real analytic, $K$ subanalytic and $b$ proper
and subanalytic, \eqref{eq:invariant} also follows from Fu and
McCrory~\cite[Theorem~4.15]{FM97}. Write $\chi_c$ for the Euler
characteristic with compact supports. For each $k\in K$, freeness
of $\tau$ off $N^\tau$ gives
\[
     \chi_c(b^{-1}(k))\equiv\chi_c(b^{-1}(k)\cap N^\tau)\pmod 2 .
\]
Thus the indicator functions of $N$ and $N^\tau$ have equal
pushforwards modulo two. Naturality of the Stiefel-Whitney homology
classes of Euler functions gives \eqref{eq:invariant}.

\medskip
\noindent{\bf An index proof of the second equality in \eqref{eq:fiber}.}
The case $r=\operatorname{rank}\nu=0$ is immediate. For $r>0$ let
$i\colon Q=P(\nu)\hookrightarrow P=P(\nu\oplus\R)$ be the inclusion,
$\pi_Q=\pi i$ and $\xi=\omega_1(\lambda)$. Projection onto $\R$
defines a transverse section of $\lambda^*$ with zero set $Q$.
Thus the mod-$2$ Gysin map satisfies $i_!(1)=\xi$, and
$i^*T_\pi\cong T_{\pi_Q}\oplus i^*\lambda^*$. By the projection formula,
\[
 i_!\wt(T_{\pi_Q})=\frac{\xi\;\wt(T_\pi)}{1+\xi},\quad
 \pi_!\left(\frac{\wt(T_\pi)}{1+\xi}\right)
       =\pi_!\wt(T_\pi)+(\pi_Q)_!\wt(T_{\pi_Q}).
\]
Here $\pi_!i_!=(\pi_Q)_!$ and $(1+\xi)^{-1}=1+\xi/(1+\xi)$ over $\F$.
Only the top classes contribute, giving
$\chi(\R P^r)+\chi(\R P^{r-1})$ modulo two.

For $\iota[v,t]=[v,-t]$ on $\R P^r$, the fixed point set is
$\R P^{r-1}\sqcup\{[0,1]\}$. Let $D=d+d^*$ act from even to odd
complex forms for an invariant metric. Each fixed component contributes
its Euler characteristic to the equivariant index $\ind_\iota D$ \cite[p.~574]{AS68}.
Indeed, $\iota$ acts by $-1$ on the normal bundle $\eta$.
In the alternating sum of exterior powers the two signs cancel,
leaving $\sum_j[\Lambda^j(\eta^*\otimes\C)]$ as the normal
factor. The metric identifies the factor with the denominator
in \cite[Theorem~2.12]{ASeg68}. Since the eigenvalues of $\iota$
are $\pm1$, the index characters at $\iota$ and at the identity
agree modulo two. Hence
\[
  \chi(\R P^r)=\ind D\equiv\ind_\iota D=\chi(\R P^{r-1})+1\pmod2 ,
\]
as required. $\qqed$

\section{The lower central series and the choice of subspaces}\label{sec:directions}

Throughout Sections~\ref{sec:directions}--\ref{sec:induction},
let $G$ be a finite $2$-group acting on $X=\Lambda\backslash L$
as in Theorem~\ref{thm:holonomy}. To apply Corollary~\ref{cor:fixed}
we shall construct compact orbits in $X\times X$ using rational
Lie subalgebras of $\gL\oplus\gL$. The rational structure on $\gL$ may vary with the point of $X$,
but on each successive quotient of the lower central series
it is independent of the point.

\subsection{The lattice at a point}
To see how the rational structure varies, fix $x=\Lambda p\in X$
and let $\Lambda_x$ be the stabilizer of $x$ under right translation
by $L$. Thus
\[
 \Lambda_x=\{b\in L:xb=x\}=p^{-1}\Lambda p .
\]
The rational structure on $\gL$ determined by $\Lambda_x$ is
\[
 \gL_{\Q,x}=\operatorname{span}_{\Q}\log\Lambda_x,\quad
              \gL_{\Q,x}\otimes_\Q\R\cong\gL .
\]
The space $\gL_{\Q,x}$ is a Lie algebra over $\Q$. A subspace
of $\gL$ is \emph{rational at $x$} if it has a basis in
$\gL_{\Q,x}$. A Lie subalgebra $\gA\subseteq\gL$ is rational
at $x$ if and only if $\Lambda_x\cap\exp\gA$ is a uniform lattice
in $\exp\gA$ \cite[p.~528]{GH09}. In particular, for $\gA$
rational at $x$ the
injective immersion
\[
       (\Lambda_x\cap\exp\gA)\backslash\exp\gA
                \longrightarrow X,\quad [b]\longmapsto xb
\]
is an embedding with compact image. We use the same criterion on
$X\times X$.

For $g\in G$ and $b\in L$, \eqref{eq:aff} gives
$\Lambda_{gx}=g(\Lambda_x)$ and $\Lambda_{xb}=b^{-1}\Lambda_x b$.
Writing $\operatorname{Ad}_b$ for the differential of conjugation
by $b$, we get
\begin{equation}\label{eq:lattice}
     \gL_{\Q,gx}=g\gL_{\Q,x},\quad
     \gL_{\Q,xb}=\operatorname{Ad}_{b^{-1}}\gL_{\Q,x}.
\end{equation}
In particular, for $v\in\gL_{\Q,x}$ we have
\[
                   \gL_{\Q,x\exp v}=\gL_{\Q,x},
\]
since $\operatorname{Ad}_{\exp(\pm v)}=\exp(\pm\operatorname{ad}v)$
is a rational polynomial in the nilpotent map
$\operatorname{ad}v=[v,-]$.

Each term of the lower central series $\gL_1=\gL$,
$\gL_{j+1}=[\gL,\gL_j]$ is rational at every $x$. Inner
automorphisms induce the identity on $\gL_j/\gL_{j+1}$. Hence by
\eqref{eq:lattice} the rational structure on $\gL_j/\gL_{j+1}$
is independent of $x$ and preserved by $G$.

\subsection{A subspace for each involution}
We use the rational structure on the successive quotients to
refine the lower central series. For a subgroup $H\leq G$, denote
its center by $Z(H)$ and let
\[
                      T=\{t\in Z(H):t^2=1\}.
\]
We regard $T$ as a vector space over $\F$ with addition given by
multiplication in $T$. For a real $H$-representation $V$, write
$V^H$ for the fixed subspace. For an involution $e\in H$, write
\[
        V^e=\{v\in V:ev=v\},\quad V^{-e}=\{v\in V:ev=-v\}.
\]

Since $T$ is central in $H$, the simultaneous eigenspaces of
$T$ on $\gL_j/\gL_{j+1}$ are $H$-invariant. They are rational
as intersections of kernels of the rational operators $t\pm1$.
Order the nonzero eigenspaces on each quotient and take inverse
images of successive partial sums. We obtain an $H$-invariant
refinement
\begin{equation}\label{eq:fil}
 \gL=\gF_1\supsetneq \gF_2\supsetneq\cdots\supsetneq \gF_{b+1}=0,\quad
 [\gL,\gF_i]\subseteq \gF_{i+1}
\end{equation}
of the lower central series. Each $\gF_i$ is rational at every $x$,
and $T$ acts by a single sign character on $\gF_i/\gF_{i+1}$.

Each nonidentity involution $e\in H$ has $\gL^{-e}\ne0$
by faithfulness. Define
\begin{equation}\label{eq:direction}
 i(e)=\max\{i:\gF_i\cap\gL^{-e}\ne0\},\quad
 U(e)=\gF_{i(e)}\cap\gL^{-e}.
\end{equation}
By maximality of $i(e)$, $e$ fixes $\gF_{i(e)+1}$ pointwise.
Hence the projection $U(e)\to\gF_{i(e)}/\gF_{i(e)+1}$ is injective.
Since $T$ commutes with $e$, the projection is $T$-equivariant.
In particular $T$ acts on $U(e)$ by a single sign character,
even when $e$ is not central.

We shall need the following bracket relations when the involution
is central. Write $Z(\gL)$ for the center of $\gL$.
\begin{lemma}\label{lem:direction}
Let $1\ne d\in T$ and $W=U(d)$. Then $W$ is $H$-invariant and
\[
                [W,\gL^d]=0,\quad [W,W]\subseteq Z(\gL)^T .
\]
For every nonidentity involution $e\in H$ we have
\begin{equation}\label{eq:either}
                  [U(e),W]=0\quad\text{or}\quad U(e)\subseteq W .
\end{equation}
\end{lemma}
\begin{proof}
The subspace $W$ is $H$-invariant by centrality of $d$. For
every involution $e\ne1$, \eqref{eq:fil} and \eqref{eq:direction}
give
\[
             [U(e),\gL^e]\subseteq \gF_{i(e)+1}\cap\gL^{-e}=0 .
\]
In particular $[W,\gL^d]=0$. Since $[W,\gL^{-d}]\subseteq\gL^d$,
the Jacobi identity gives
\[
    [[W,W],\gL]\subseteq[W,[W,\gL]]\subseteq[W,\gL^d]=0 .
\]
Moreover $T$ acts on $W$ by a single sign character and therefore
fixes $[W,W]$ pointwise.

If $i(e)<i(d)$ then $W\subseteq\gL^e$, and if $i(d)<i(e)$ then
$U(e)\subseteq\gL^d$. Either inclusion gives $[U(e),W]=0$.
If $i(e)=i(d)=i$, then $d$ acts by $-1$ on $\gF_i/\gF_{i+1}$
since $W\ne0$. The $T$-equivariant injection of $U(e)$ into
$\gF_i/\gF_{i+1}$ gives $U(e)\subseteq\gF_i\cap\gL^{-d}=W$.
\end{proof}

We shall need the same construction for $H'=C_H(a)$, where $a$
is an involution in $H$. We have
\[
          T'=\{t\in Z(H'):t^2=1\}\supseteq\langle T,a\rangle .
\]
Refine each $\gF_i/\gF_{i+1}$ by the simultaneous eigenspaces
of $T'$. Since $T\subseteq T'$, the new filtration is of the
same kind for $H'$ and retains every $\gF_i$. Write $U'(e)$
for the subspace in \eqref{eq:direction} for $1\ne e\in H'$
with $e^2=1$. The last term on which $e$ acts nontrivially is
contained in $\gF_{i(e)}$. Hence
\begin{equation}\label{eq:refinement}
                              U'(e)\subseteq U(e).
\end{equation}
When $H'=H$ we keep the same filtration.

\section{The interchange of factors on a product of nilmanifolds}\label{sec:reflection}

For the central translation $\sigma_0$ and each nonidentity
involution $d\in G$, we must prove $z_H(E)=0$ for
$E=\Fix_X(d\sigma_0)$ and $H=C_G(d)$. Using Section~\ref{sec:directions},
we realize $E$ as a fixed point set on the diagonal of $X\times X$.
To iterate Corollary~\ref{cor:fixed}, we impose hypotheses that
pass to the other fixed point sets.

\begin{theorem}\label{thm:criterion}
Let $H\leq G$ and fix a filtration \eqref{eq:fil} as in
Section~\ref{sec:directions}. Let $E$ be a nonempty closed embedded
$H$-invariant submanifold of $X$ and let $1\ne d\in T$.
Suppose the following conditions hold.
\begin{enumerate}
\item[(i)] In the left invariant frame $T_xE=\gP$ for all $x\in E$,
where $\gP$ is a Lie subalgebra of $\gL$ satisfying
\[
                         Z(\gL)^T\subseteq\gP\subseteq\gL^d .
\]
\item[(ii)] For every $x\in E$, $d\gL_{\Q,x}=\gL_{\Q,x}$.
\item[(iii)] For every nonidentity involution $e\in H$, every $u\in U(e)$
and every $x\in E$,
\begin{equation}\label{eq:half}
                   x\exp(2u)=x\quad\Longrightarrow\quad x\exp u\in E .
\end{equation}
\end{enumerate}
Then $z_H(E)=0$ in $H_{\dim E}(BH)$.
\end{theorem}

Condition (i) leads to the bracket relations in \eqref{eq:brackets},
while (ii) ensures compactness of the orbits. We use (iii) with
$e=d$ to identify the fixed point set on the diagonal. We require
\eqref{eq:half} for every involution because a noncentral involution
can become central in the next subgroup. After verifying the
hypotheses for the initial fixed point sets and their successors,
we prove Theorem~\ref{thm:criterion} in Section~\ref{sec:induction}.

\subsection{The first fixed point manifolds}
We begin by constructing $\sigma_0$. Since $\gL$ is nilpotent,
its center is nonzero. The equations defining the center are
rational with respect to $\gL_{\Q,\Lambda}$, where $\Lambda$
denotes the identity coset. Hence
\[
                    Z(L)/(\Lambda\cap Z(L))
\]
is a positive-dimensional torus. Since
$\Lambda_x\cap Z(L)=\Lambda\cap Z(L)$ for every $x\in X$, the linear
part of the $G$-action preserves the central lattice by \eqref{eq:aff}.

As in \cite[Lemma~2.2(ii)]{DF16}, the elements of order two
in the central torus form a set of odd cardinality. The $2$-group
$G$ therefore fixes an element of order two. Choose a representative
$s\in Z(L)$, so that $s\notin\Lambda$, $s^2\in\Lambda$ and
$g(s)s^{-1}\in\Lambda$ for all $g\in G$. It follows that
\[
                       \sigma_0\colon X\longrightarrow X,\quad x\longmapsto xs
\]
is an involution commuting with $G$. No point of $X$ is fixed since
$s\notin\Lambda\cap Z(L)$. In the left invariant frame the derivative
of $\sigma_0$ is the identity.

\begin{lemma}\label{lem:initial}
For a nonidentity involution $a\in G$ let
\[
                  E=\Fix_X(a\sigma_0)=\{x\in X:ax=xs\},\quad H=C_G(a).
\]
If $E\ne\varnothing$, then $H,E$ and $d=a$ satisfy the hypotheses
of Theorem~\ref{thm:criterion} for any choice of \eqref{eq:fil}.
\end{lemma}
\begin{proof}
Since $H$ commutes with $a\sigma_0$, $E$ is an $H$-invariant
closed embedded submanifold. We have $a\in T$ and $T_xE=\gL^a$,
which gives (i). For $x\in E$, \eqref{eq:lattice} gives
\[
                  a\gL_{\Q,x}=\gL_{\Q,xs}=\gL_{\Q,x}.
\]
For $u\in U(e)$ we have $au=\pm u$. If $x\in E$ and $x\exp(2u)=x$,
then by \eqref{eq:aff},
\[
           a(x\exp u)=xs\exp(\pm u)=(x\exp u)s .
\]
Thus $x\exp u\in E$.
\end{proof}

\subsection{The diagonal}
We now pass from the initial fixed point sets to any triple
$H,E,d$ satisfying the hypotheses of Theorem~\ref{thm:criterion}.
By the $H$-invariance of $E$ and \eqref{eq:aff}, $H$ preserves
$\gP$. Take $W=U(d)$. Since $\gP\subseteq\gL^d$ and
$W\subseteq\gL^{-d}$, Lemma~\ref{lem:direction} implies
\begin{equation}\label{eq:brackets}
       \gP\cap W=0,\quad [\gP,W]=0,\quad [W,W]\subseteq Z(\gL)^T\subseteq\gP .
\end{equation}
For $x\in E$ and $w\in W$, the point $x\exp w$ need not determine
$x$ and $w$. To avoid any ambiguity in interchanging $x\exp w$
and $x\exp(-w)$, we consider
\begin{equation}\label{eq:Y}
 Y=\{(x\exp w,x\exp(-w)):x\in E,\quad w\in W\}\subseteq X\times X.
\end{equation}

Write $\Delta E=\{(x,x):x\in E\}$.

\begin{lemma}\label{lem:diagonal}
The subset $Y$ is a closed embedded submanifold invariant under the
diagonal $H$-action and the involution $\sigma(y,z)=(z,y)$. The
$H$-action is free. In the product frame the tangent space of $Y$ is
\[
                \gA=\{(v+w,v-w):v\in\gP,\quad w\in W\}.
\]
Moreover $Y^\sigma=\Delta E$ has codimension $\dim W>0$ in $Y$.
\end{lemma}
\begin{proof}
For $x\in E$, the orbit $x\exp\gP$ is the component of $x$ in $E$.
Indeed, the left invariant vector fields associated to $\gP$ are
complete on $E$ and span $TE$, so the orbits are open in $E$.
The orbit map induces a diffeomorphism
\[
      (\Lambda_x\cap\exp\gP)\backslash\exp\gP\longrightarrow x\exp\gP .
\]
Compactness of the component gives rationality of $\gP$ at $x$.
Also $W=\gF_{i(d)}\cap\gL^{-d}$ is rational at $x$ by
\eqref{eq:fil} and (ii).

By \eqref{eq:brackets}, $\gP\oplus W$ is a Lie subalgebra and
$d(v+w)=v-w$ for $v\in\gP$, $w\in W$. Thus
\[
       \gA=\operatorname{graph}(d|_{\gP\oplus W})
                          \subseteq\gL\oplus\gL
\]
is a Lie subalgebra rational at $(x,x)$. Since $[\gP,W]=0$,
\[
 (x,x)\exp\gA
   =\{(y\exp w,y\exp(-w)):y\in x\exp\gP,\quad w\in W\}.
\]
Each component of $E$ therefore contributes one compact embedded
orbit to $Y$. Since $E$ has finitely many components and two
orbits are disjoint or equal, $Y$ is a finite disjoint union of
compact submanifolds with tangent space $\gA$ in the product frame.

By \eqref{eq:aff}, $H$ preserves $Y$ and acts freely. Under the
first projection $\gA\cong\gP\oplus W$, $H$ acts by restriction
and $\sigma$ acts by $d$, since interchange sends $(u,du)$ to $(du,u)$.
Finally $x\exp w=x\exp(-w)$ if and only if $x\exp(2w)=x$.
By (iii) with $e=d$, the common value lies in $E$. Conversely
$w=0$ gives $\Delta E\subseteq Y^\sigma$.
\end{proof}

\subsection{The graphs of involutions}
It remains to examine the other fixed point sets in
Corollary~\ref{cor:fixed}. For $1\ne a\in H$ with $a^2=1$ and
$D_a=\Fix_Y(a\sigma)\ne\varnothing$, let $E'$ be the image of
$D_a$ under the first projection. Then
\begin{equation}\label{eq:graph}
      D_a=Y\cap\operatorname{graph}(a),\quad
      E'=\{y\in X:(y,ay)\in Y\}.
\end{equation}
Let $H'=C_H(a)$ and use $T',U'(e)$ as in Section~\ref{sec:directions}.
The next lemma allows us to repeat the construction for $H'$ and $E'$.

\begin{lemma}\label{lem:return}
The first projection identifies $D_a$ equivariantly with a closed
embedded $H'$-invariant submanifold $E'$ of $X$. In the left invariant frame
\[
                    T_yE'=\gP'=\gP^a\oplus W^{-a}.
\]
The hypotheses of Theorem~\ref{thm:criterion} hold for $H',E'$ and
\begin{equation}\label{eq:next}
       d'=\begin{cases}
               da &\text{if } a\notin T,\\
               a  &\text{if } a\in T.
           \end{cases}
\end{equation}
If $a\in T$, then $a$ fixes $W$ pointwise.
\end{lemma}

\begin{proof}
The fixed point set $D_a$ is a closed embedded submanifold of
$Y$. By \eqref{eq:graph}, the first projection embeds $D_a$
$H'$-equivariantly in $X$ with inverse on $E'$ given by
$y\mapsto(y,ay)$. Under $\gA\cong\gP\oplus W$ in
Lemma~\ref{lem:diagonal}, $a\sigma$ acts by $ad=da$. Hence
\[
      T_yE'=(\gP\oplus W)^{da}=\gP^a\oplus W^{-a}=\gP'
                    \quad(y\in E').
\]
In particular $\gP'$ is a Lie subalgebra. Also
$Z(\gL)^{T'}\subseteq\gP^a$ since $T'\supseteq\langle T,a\rangle$
and $Z(\gL)^T\subseteq\gP$.

For $y\in E'$ choose $x\in E$ and $w\in W$ such that
\begin{equation}\label{eq:displace}
                 y=x\exp w,\quad ay=x\exp(-w).
\end{equation}
If $a\notin T$, then $1\ne da\in T'$ and $\gP'\subseteq\gL^{da}$.
By \eqref{eq:lattice}, (ii) at $x$ and $dw=-w$,
\[
  a\gL_{\Q,y}=\gL_{\Q,ay}
     =\operatorname{Ad}_{\exp w}\gL_{\Q,x}
     =d\operatorname{Ad}_{\exp(-w)}\gL_{\Q,x}=d\gL_{\Q,y}.
\]
Thus $da$ preserves $\gL_{\Q,y}$.

If $a\in T$, then $aw=\pm w$ with the same sign on $W$.
The negative sign in \eqref{eq:displace} would give
$(ax)\exp(-w)=x\exp(-w)$, contrary to freeness. Thus $a|_W=1$
and $\gP'=\gP^a$. Now $ay=y\exp(-2w)$ gives
$y=a^2y=y\exp(-4w)$. Hence $-4w\in\log\Lambda_y$ and
$w\in\gL_{\Q,y}$. By \eqref{eq:lattice},
\[
     a\gL_{\Q,y}=\gL_{\Q,ay}=\gL_{\Q,y\exp(-2w)}=\gL_{\Q,y}.
\]
We have proved (i) and (ii) for both choices in \eqref{eq:next}.

For (iii), take $u\in U'(e)\subseteq U(e)$ for a nonidentity
involution $e\in H'$ as in \eqref{eq:refinement}. Suppose
$y\exp(2u)=y$. Since $a\in T'$, we have $au=\pm u$. Applying
$a$ to $y\exp u=y\exp(-u)$ gives
\[
                a(y\exp u)=(ay)\exp u=(ay)\exp(-u).
\]
If $u\in W$, use the minus sign to obtain
\[
     (y\exp u,a(y\exp u))=(y,ay)(\exp u,\exp(-u))
                          \in (y,ay)\exp\gA\subseteq Y .
\]
Otherwise $[u,W]=0$ by \eqref{eq:either}. Thus
$x\exp(2u)=y\exp(2u)\exp(-w)=x$ and $x\exp u\in E$ by (iii)
for $E$. Using $(ay)\exp u$ and \eqref{eq:displace}, we obtain
\[
 (y\exp u,a(y\exp u))=
       ((x\exp u)\exp w,(x\exp u)\exp(-w))\in Y .
\]
In either case $y\exp u\in E'$ by \eqref{eq:graph}.
\end{proof}

\section{Successive central involutions and the vanishing theorem}\label{sec:induction}

To prove Theorem~\ref{thm:criterion} by induction on $|H|$, we
must bound the number of steps with $H$ unchanged.
Suppose that $H,E,d$ give a counterexample.
Form $Y$ as in \eqref{eq:Y} and let $\sigma$ interchange the factors.
By Lemma~\ref{lem:diagonal}, $D_1=\Delta E$ has positive codimension
and $TY\cong Y\times(\gP\oplus W)$ equivariantly, with
\[
               (h,\epsilon)(v,w)=(hv,(-1)^\epsilon hw)
                      \quad\text{for }(h,\epsilon)\in H\times C_2 .
\]
Since $z_H(D_1)=z_H(E)\ne0$, Corollary~\ref{cor:fixed} implies
that $z_{H'}(D_a)\ne0$ for some nonidentity involution $a\in H$,
where $H'=C_H(a)$. By Lemma~\ref{lem:return}, $D_a$ is identified
with $E'$ and we have the two possibilities in \eqref{eq:next}.
\[
\begin{tikzcd}[column sep=5.5em,row sep=3.0em]
 (H,E,d) \arrow[r,"{\text{Lemma~\ref{lem:diagonal}}}"] &
 z_H(\Delta E)\ne0 \arrow[r,"{\text{Corollary~\ref{cor:fixed}}}"] &
 z_{H'}(D_a)\ne0 \arrow[dl,"{\text{Lemma~\ref{lem:return}}}"'] \\
 (H,E',a) \arrow[u,dashed,"{\text{iterate}}"'] &
 z_{H'}(E')\ne0 \arrow[l,"{H'=H}"'] \arrow[r,"{H'<H}"'] &
 (H',E',da)
\end{tikzcd}
\]
If $H'<H$, induction applies. If $H'=H$, we can repeat the
construction with $E',a$ in place of $E,d$, but we may still have
$\dim E'=\dim E$. We therefore examine the signs of the action
of $T$, as in the flat case of Hamrick and Royster~\cite[Lemmas~6 and~7]{HR82}.

\subsection{Linear independence in the center}
Consider a sequence of steps in which $H$ stays fixed. Start
with $H,E_0,d_1$ as in Theorem~\ref{thm:criterion} and retain the
filtration \eqref{eq:fil}. Recall that $T=\{t\in Z(H):t^2=1\}$.
At step $i$, take $W_i=U(d_i)$, form $Y$ from $E_{i-1},W_i$
as in \eqref{eq:Y} and let $\sigma$ interchange the factors.
If possible, choose $1\ne d_{i+1}\in T$ with
$D_{d_{i+1}}=\Fix_Y(d_{i+1}\sigma)\ne\varnothing$.
Let $E_i$ be the image of $D_{d_{i+1}}$ under the first projection.
Lemma~\ref{lem:return} allows us to continue with $E_i,d_{i+1}$.
Moreover, by \eqref{eq:displace}, for each $x_i\in E_i$ there are
$x_{i-1}\in E_{i-1}$ and $w_i\in W_i$ with
\begin{equation}\label{eq:chain}
      x_i=x_{i-1}\exp w_i,\quad d_{i+1}x_i=x_{i-1}\exp(-w_i).
\end{equation}

\begin{lemma}\label{lem:successive}
If we can carry out $m$ such steps, then
\begin{equation}\label{eq:triangular}
                d_k|_{W_i}=1\quad\text{for }1\leq i<k\leq m+1 .
\end{equation}
Consequently $d_1,\ldots,d_{m+1}$ are linearly independent in $T$
and $m<\dim_{\F}T$.
\end{lemma}
\begin{proof}
For each $i$, define $\chi_i\colon T\to\F$ by
$t|_{W_i}=(-1)^{\chi_i(t)}$. Then $\chi_i$ is linear and
$\chi_i(d_i)=1$. Suppose $\chi_j(d_k)=1$ for some $j<k$, and
choose such a pair with $k-j$ minimal. Consider
\[
 (\chi_j,\ldots,\chi_{k-1})\colon
        \langle d_{j+1},\ldots,d_k\rangle\longrightarrow\F^{k-j}.
\]
By minimality, $d_k$ maps to the first basis vector and
$\chi_i(d_\ell)=0$ for $j\leq i<\ell<k$. Thus the images of
$d_k,d_{j+1},\ldots,d_{k-1}$, in that order, form the columns
of a lower triangular matrix with diagonal entries one. Taking
a preimage of $(1,\ldots,1)$, we obtain $g\in\langle d_{j+1},\ldots,d_k\rangle$ acting by $-1$
on every $W_i$ for $j\leq i<k$. In particular $g\ne1$.

Choose $x_{k-1}\in E_{k-1}$ and use \eqref{eq:chain} backwards
to obtain $x_{i-1}$ and $w_i$ for $i=k-1,\ldots,j$.
For $j\leq i<\ell<k$ we have $W_i\subseteq\gL^{d_\ell}$,
so $[W_i,W_\ell]=0$ by Lemma~\ref{lem:direction}. Thus
$\mathfrak b=\operatorname{span}_{\R}\{w_j,\ldots,w_{k-1}\}$
is abelian since we take only one vector from each $W_i$.
Each $w_i$ spans a $T$-invariant subspace, so $T$ preserves
$\mathfrak b$. By \eqref{eq:chain}, all the $x_i$
and $d_{i+1}x_i=x_i\exp(-2w_i)$ for $j\leq i<k$ lie in one
$\exp\mathfrak b$-orbit. By \eqref{eq:aff}, each $d_{i+1}$
preserves the orbit. Hence $gx_{k-1}=x_{k-1}\exp v$ for some
$v\in\mathfrak b$. Since $gv=-v$,
\[
       g(x_{k-1}\exp(v/2))=x_{k-1}\exp v\exp(-v/2)=x_{k-1}\exp(v/2),
\]
contrary to freeness. Hence \eqref{eq:triangular} holds.

The full matrix $(\chi_i(d_k))_{1\leq i,k\leq m+1}$ is therefore
lower triangular with diagonal entries one, proving linear independence.
\end{proof}

\subsection{Proofs of Theorems~\ref*{thm:criterion} and~\ref*{thm:holonomy}}
\begin{proof}[Proof of Theorem~\ref{thm:criterion}]
Suppose the theorem fails and choose a counterexample with
$|H|$ minimal among all choices of $H,E,d$ and \eqref{eq:fil}.
At each step the minimality of $|H|$ forces $C_H(a)=H$.
Hence $a\in T$ and $d'=a$ by \eqref{eq:next}. Starting with
$E_0=E$ and $d_1=d$, we can therefore take $\dim_{\F}T$ successive
steps with the same filtration, contrary to Lemma~\ref{lem:successive}.
\end{proof}

\begin{proof}[Proof of Theorem~\ref{thm:holonomy}]
By \eqref{eq:sylow} we may assume that $G$ is a $2$-group.
We return to the central translation $\sigma_0$ of
Section~\ref{sec:reflection}. For $1\ne a\in G$ with $a^2=1$ and
$\Fix_X(a\sigma_0)\ne\varnothing$, we obtain from
Lemma~\ref{lem:initial} and Theorem~\ref{thm:criterion} that
\[
                  z_{C_G(a)}(\Fix_X(a\sigma_0))=0 .
\]
Since $\sigma_0$ acts freely on $X$ and trivially on $\gL$ in the
left invariant frame, Corollary~\ref{cor:fixed} gives
$z_G(X)=f_*[X/G]_2=0$. The argument in Section~\ref{sec:bordism}
now proves Theorem~\ref{thm:bounds} and Corollary~\ref{cor:cover}.
\end{proof}

\section{The integral fundamental class for cyclic holonomy}\label{sec:example}

We turn from Theorem~\ref{thm:holonomy} to the integral class
$f_*[M]$. In Theorem~\ref{thm:cyclic}(i) and (ii) we take a free
cyclic action on a circle bundle $X$ over a torus. A cap product
reduces both calculations to $H_1(BG;\Z)$. In
Sections~\ref{sec:example} and~\ref{sec:forget} we use integral
coefficients unless otherwise specified.

\subsection{Cyclic groups and circle bundles}
To fix conventions for the cap product, let $G=C_\ell$ with
generator $g$, where $\ell>1$.
For $j\in\Z/\ell$ let $\C_j$ be the complex line on which $g$
acts by $e^{2\pi i j/\ell}$. Write $u\in H^2(BC_\ell;\Z)$ for the
first Chern class of $EC_\ell\times_{C_\ell}\C_1$.
Use the scalar action on $S^\infty$ to form $BC_\ell=S^\infty/C_\ell$.
For $r\geq1$ let $e_{\ell,r}$ be the image in $H_{2r-1}(BC_\ell;\Z)$
of the fundamental class of the $(2r-1)$-skeleton $S^{2r-1}/C_\ell$,
oriented by the boundary of the complex unit ball.
By the cellular chain complex \cite[Example~2.43]{Hat02},
\begin{equation}\label{eq:cyclicgroups}
 H_{2r-1}(BC_\ell;\Z)=(\Z/\ell)e_{\ell,r},\quad
 H_{2r}(BC_\ell;\Z)=0 .
\end{equation}
The first $r-1$ coordinates on $S^{2r-1}$ give a transverse
section of the bundle associated to $\C_1^{\oplus(r-1)}$ over
$S^{2r-1}/C_\ell$. With the complex normal orientation the zero
set is the positively oriented last coordinate circle modulo $C_\ell$.
Hence
\begin{equation}\label{eq:lenscap}
 u^{r-1}\cap e_{\ell,r}=e_{\ell,1},\quad
 u^{r-1}\cap-\colon H_{2r-1}(BC_\ell;\Z)
                 \stackrel{\cong}{\longrightarrow}H_1(BC_\ell;\Z).
\end{equation}

For a finite group $H$ and $i>0$ the coefficient sequence
$0\to\Z\to\Q\to\Q/\Z\to0$ gives an isomorphism
\begin{equation}\label{eq:character}
 \operatorname{Hom}(H_i(BH;\Z),\Q/\Z)
  =H^i(BH;\Q/\Z)\stackrel{\delta}{\longrightarrow} H^{i+1}(BH;\Z)
\end{equation}
by the universal coefficient theorem and the vanishing of rational
cohomology in positive degrees. By \eqref{eq:lenscap} for $r=2$,
$u$ has order $\ell$, so $\chi=\delta^{-1}u$ is a faithful
character of $C_\ell$. For every $r$, $\chi\smile u^{r-1}$ takes
$e_{\ell,r}$ to $\chi(e_{\ell,1})$. Since $\delta$ commutes with
cup product on the right by integral classes,
$\delta(\chi\smile u^{r-1})=u^r$ generates $H^{2r}(BC_\ell;\Z)$.

We next describe the circle bundles common to both constructions.
Let $\Lambda_V$ be a lattice in a real vector space $V$ and
$B$ an alternating form on $V$ integral on $\Lambda_V$. Give
$L=V\times\R$ the group law
\begin{equation}\label{eq:circle}
 (v,t)(w,t')=(v+w,t+t'+B(v,w)).
\end{equation}
The commutator is $(0,2B(v,w))$. Reducing first $v$ modulo
$\Lambda_V$ and then $t$ modulo $\Z$ shows that
$\Lambda=\Lambda_V\times\Z$ is a uniform lattice. Write $[v,t]$
for the class of $(v,t)$ in $X=\Lambda\backslash L$. Central
translation makes $X$ a circle bundle over $V/\Lambda_V$.
For an automorphism $A$ of $V$ of order
$\ell$ preserving $\Lambda_V$ and $B$, and an integer $s$, let
\begin{equation}\label{eq:generator}
 g[v,t]=[Av,t+s/\ell].
\end{equation}
The lift $\gamma(v,t)=(Av,t+s/\ell)$ normalizes $\Lambda$
and $\gamma^\ell$ is translation by $(0,s)$.

Suppose $G$ acts freely on $X$. Then
$\Gamma=\langle\Lambda,\gamma\rangle$ acts freely on $L$.
Since $\Lambda$ has finite index in $\Gamma$, the action is
properly discontinuous and cocompact. Every element of $\Gamma$
is affine on the vector space $V\times\R$, so an element of
finite order would fix the barycenter of an orbit. Thus $\Gamma$
is torsion-free. Since $A$ has order $\ell$, we have
$\Gamma\cap L=\Lambda$. Hence $M=X/G$ is an infranilmanifold with
holonomy covering $q$ and is almost flat \cite[Lemma~6.5]{FH83}.
Indeed, choose an $A$-invariant inner product on $V$ and take
$(0,1)$ orthogonal to $V$ of length $\epsilon$. The left invariant
metric descends to $M$. For $0<\epsilon\leq1$ the diameter is
bounded by the diameter at $\epsilon=1$. By \eqref{eq:circle}
the structure constants in an orthonormal frame are $O(\epsilon)$,
so the Koszul formula gives sectional curvature $O(\epsilon^2)$.
A rescaling independent of $\epsilon$ makes the diameter at most one.

\subsection{Holonomy of order four}\label{subsec:four}
For Theorem~\ref{thm:cyclic}(i), take $\Lambda_V=\Z^2$,
$B(v,w)=\det(v,w)$, $A$ the counterclockwise rotation through
$\pi/2$ and $s=1$ in \eqref{eq:generator}. Since every nontrivial
subgroup of $C_4$ contains $g^2$, it suffices to rule out fixed
points of $g^2$. If $g^2[v,t]=[v,t]$, then $-2v=b\in\Z^2$ and
$1/2=k+\det(b,v)=k$ for some $k\in\Z$, a contradiction. Thus the
action is free and preserves the standard orientation.

Write $x,y,z$ for left translations by $((1,0),0)$, $((0,1),0)$
and $((0,0),1)$, respectively. The relations in $\Gamma$ are
\[
 [x,y]=z^2,\quad z\text{ central},\quad
 \gamma x\gamma^{-1}=y,\quad
 \gamma y\gamma^{-1}=x^{-1},\quad \gamma^4=z .
\]
Indeed, every word reduces to $x^a y^b z^c\gamma^j$ with
$0\leq j<4$. The linear part determines $j$, and the lattice
coordinates then determine $a,b,c$. Denote images in the abelianization by bars.
We have $\bar x=\bar y=-\bar x$ and $2\bar z=0$, $\bar z=4\bar\gamma$.
Thus
\[
 H_1(M;\Z)=C_8\langle\bar\gamma\rangle
             \oplus C_2\langle\bar x\rangle .
\]
The homomorphism $f_*\colon H_1(M;\Z)\to C_4$ sends
$\bar\gamma$ to a generator and $\bar x$ to zero.

Since $f_*$ is onto, $f^*\chi$ has order four. As
$H^1(M;\Q)=0$, the connecting homomorphism is injective on
$H^1(M;\Q/\Z)$, so $f^*u=\delta f^*\chi$ has order four.
By Poincar\'e duality $f^*u\cap[M]$ also has order four.
Its $\bar\gamma$-coordinate is therefore $2$ or $6$ modulo eight.
Thus
\begin{equation}\label{eq:cap}
        u\cap f_*[M]=f_*(f^*u\cap[M])=2\quad\text{in }C_4 .
\end{equation}
By \eqref{eq:lenscap}, $f_*[M]=2e_{4,2}$. In particular,
$f_*[M]_2=0$ as in Theorem~\ref{thm:holonomy}. We shall use
\eqref{eq:cap} again in Section~\ref{sec:forget} to rule out an
extension of the underlying four-sheeted covering over an oriented filling.

To see that $M$ is spin, recall that $\omega_2(M)$ is the second
Wu class since $M$ is oriented. Hence $\omega_2(M)=0$ because
$\mathrm{Sq}^2$ is zero on $H^1(M;\F)$.
For every spin structure $\mathfrak t$ on $M$,
\[
 [M,\mathfrak t]=0\quad\text{in }\Omega_3^{\mathrm{Spin}},\quad
 [M,\mathfrak t,f]\ne0\quad\text{in }\Omega_3^{\mathrm{Spin}}(BC_4).
\]
The first assertion follows from Theorem~\ref{thm:bounds} and
\cite[Example~9, p.~47]{Sto68}. The second follows from
\eqref{eq:cap} since a spin filling over $BC_4$ would be oriented.

\subsection{Holonomy of odd prime order}\label{subsec:odd}
McReynolds~\cite[Section~6.1]{McR04} studied Heisenberg
infranilmanifolds with holonomy of odd prime order in connection
with cusp cross-sections. Before constructing the examples in
Theorem~\ref{thm:cyclic}(ii), we establish a lower bound on the
dimension that applies to arbitrary holonomy groups.

\begin{lemma}\label{lem:primebound}
If a prime $p$ divides the order of the holonomy group of a connected
almost flat $n$-manifold, then $n\geq p$.
\end{lemma}
\begin{proof}
Choose an element $g$ of order $p$ in the holonomy group and
a lift $\gamma=(b,g)\in\Gamma$. Conjugation by $\gamma$ preserves
$\Lambda$, so its differential $T=\operatorname{Ad}_b\rho(g)$
preserves $\operatorname{span}_{\Q}\log\Lambda$. Since $\Gamma$
is torsion-free, $\gamma^p\in\Lambda$ is nontrivial and $T$ fixes
$\log(\gamma^p)\ne0$. As in Section~\ref{sec:directions}, $T$ and
$\rho(g)$ agree on the successive quotients of the lower central
series. Their common characteristic polynomial therefore has
rational coefficients and a root at $1$. Since $\rho$ is faithful,
$\rho(g)$ has order $p$ and has a primitive $p$-th root of unity
as an eigenvalue. Thus $(t-1)(1+t+\cdots+t^{p-1})$ divides the
characteristic polynomial, proving $n\geq p$.
\end{proof}

In particular, if $0<n<p$, then $p\nmid|G|$, so transfer implies
$H_n(BG;\mathbb F_p)=0$.

For each odd prime $p=2m+1$ we realize all dimensions $n=p+2d$
with $0\leq d<m$, including the lower bound $p$. We let $C_p$ fix
$2d$ directions on the base of the circle bundle and choose $B$
nondegenerate on them to obtain a nonzero Chern number on the
fixed tori. In \eqref{eq:circle} take
\[
 \Lambda_0=\Z^p/\Z(1,\ldots,1),\quad V_0=\Lambda_0\otimes\R,\quad
 \Lambda_V=\Lambda_0\oplus\Z^{2d},\quad V=V_0\oplus\R^{2d}.
\]
Write $e_j$ for the images of the standard basis vectors,
indexed by $j\in\Z/p$. Let $Ae_j=e_{j+1}$ and let $A$ act
trivially on $\R^{2d}$. On $V_0$ take the alternating form
\[
 B_0(e_i,e_j)=
 \begin{cases}
 (p+1)/2 & j=i+1,\\
 -(p+1)/2 & j=i-1,\\
 0 & \text{otherwise}.
 \end{cases}
\]
The row sums vanish and the kernel on $\R^p$ consists of constant
vectors, since $a_{i+1}=a_{i-1}$ for all $i$ implies all the $a_i$
are equal. Thus $B_0$ is well defined and nondegenerate on $V_0$.
Let $B'$ be the sum of the standard determinant forms on the
$d$ coordinate planes of $\R^{2d}$ and take $B=B_0\oplus B'$.
Then $A$ preserves $B$ and $\Lambda_V$.
Choose $s\in\Z$ whose residue is a nonsquare in $\mathbb F_p^\times$
and use \eqref{eq:generator} with $\ell=p$.

Write $T_d=\R^{2d}/\Z^{2d}$, with $T_0$ a point, and take
\[
                 v=\frac1p\sum_{j=0}^{p-1}j e_j\in V_0 .
\]
We have $(A-1)v=e_0$ since $\sum_j e_j=0$, and $v$ has order
$p$ modulo $\Lambda_0$ since the coefficients $j/p$ are not all congruent
modulo $\Z$. The characteristic polynomial of $A|_{V_0}$ is
$1+t+\cdots+t^{p-1}$. Thus $|\det((1-A)|_{V_0})|=p$, so $v$
generates the fixed subgroup on $V_0/\Lambda_0$. The fixed tori
on $V/\Lambda_V$ are
\[
                 F_k=\{kv+\Lambda_0\}\times T_d,\quad k\in\mathbb F_p .
\]
Over $F_k$ we return $A(kv)=kv+ke_0$ to $kv$ by left translation
by $(-ke_0,0)$. Since
\[
       B_0(e_0,v)=\frac{(p+1)(2-p)}{2p}=\frac1p-\frac{p-1}{2},
\]
the translation on the circle fiber is
\begin{equation}\label{eq:weights}
   s/p-k^2B_0(e_0,v)\equiv w_k/p\pmod\Z,\quad
   w_k=s-k^2\in\mathbb F_p^\times .
\end{equation}
Since $p$ is prime and $w_k\ne0$ for every $k$, the action on $X$
is free. The quotient $M$ is orientable since $\det A=1$.
As $TX$ is trivial, $q^*\omega_2(M)=\omega_2(X)=0$.
Transfer for the odd degree covering $q$ gives $\omega_2(M)=0$.

\subsection{The contributions of the fixed tori}
To compute $f_*[M]$, we extend the action on $X$ to the associated
disk bundle. Let $D^2\subset\C$ be the closed unit disk and let
$E$ be the quotient of $V\times D^2$ by the action
\[
 b\cdot(y,\xi)=(y+b,e^{2\pi i B(b,y)}\xi),\quad b\in\Lambda_V.
\]
Integrality of $B$ gives the action law, and $\xi=e^{2\pi i t}$
identifies $\partial E$ with $X$. Write $\zeta=e^{2\pi i/p}$.
Since $A$ preserves $B$, the action of $g$ extends by $(y,\xi)\mapsto(Ay,\zeta^s\xi)$.
By \eqref{eq:weights} the fixed set consists of the $F_k$ on
the zero section.

The eigenvalues of $A|_{V_0}$ are the nontrivial $p$-th roots
of unity, each occurring once. Choose a complex structure on
$V_0$ with weights $1,\ldots,m$, one from each conjugate pair.
Along the zero section, $TE$ splits equivariantly as the tangent
bundle of the base and the complex line defining $E$. Thus the
normal bundle of $F_k$ is
\begin{equation}\label{eq:fixednormal}
 N_k=\bigoplus_{j=1}^m\C_j\oplus(\eta\otimes\C_{w_k}),
\end{equation}
where the $\C_j$ denote trivial bundles with the indicated actions
and $\eta$ is the line bundle on $T_d$ defined by the same lattice
action as for $E$, with $B'$ in place of $B$. Indeed,
$B=B_0\oplus B'$ makes the action of $\Z^{2d}$ on the fiber
independent of $k$.
Orient $T_d$ by the coordinate planes and $E$ by $V_0$, $T_d$
and the complex fiber. Give $M$ the orientation induced from
$\partial E$.

We compute $c_1(\eta)$ directly from the lattice action.
On each coordinate two-torus, use the unit square with coordinates
$(x,y)$ and take a section equal to $1$ on the bottom and left
edges. The lattice action prescribes $e^{2\pi i y}$ on the right
and $e^{-2\pi i x}$ on the top. The winding number along the
positive boundary is $1+1=2$, the first Chern number. Since $B'$ is a sum of determinant
forms, $\eta$ is the tensor product of the pullbacks from the $d$
factors. Writing $u_i$ for the positive generator of $H^2(T^2;\Z)$
pulled back from the $i$-th factor, we obtain
\begin{equation}\label{eq:chernnumber}
         c_1(\eta)=2\sum_{i=1}^d u_i,\quad
         \pair{c_1(\eta)^d}{[T_d]}=2^d d! .
\end{equation}

Remove disjoint invariant open tubular neighborhoods of the
$F_k$ from $E$. The action on the complement is free since
$p$ is prime. The oriented boundary of the quotient is
$M\sqcup\bigsqcup_k(-Z_k)$, where the $Z_k$ are the lens
space bundles
\[
 \pi_k\colon Z_k=S(N_k)/C_p\longrightarrow T_d .
\]
Orient $S(N_k)$ as the boundary of the normal disk bundle and
let $b_k\colon Z_k\to BC_p$ classify $S(N_k)\to Z_k$. As in
Proposition~\ref{prop:bord}, the boundary coverings extend together
over the quotient. Here the quotient is oriented, so the relative
fundamental class gives
\begin{equation}\label{eq:excision}
                f_*[M]=\sum_{k\in\mathbb F_p}(b_k)_*[Z_k]
                           \quad\text{in } H_n(BC_p;\Z).
\end{equation}

To evaluate each summand in \eqref{eq:excision}, we use a transverse
section to reduce to circles as in \eqref{eq:lenscap}. We take the
coefficients of $e_{p,r}$ in $\mathbb F_p$.

\begin{lemma}\label{lem:lens}
For every $k\in\mathbb F_p$ we have
\[
       (b_k)_*[Z_k]=\frac{(-2)^d d!}{m!\;w_k^{d+1}}\;e_{p,m+d+1}.
\]
\end{lemma}
\begin{proof}
Let $L_k=S(N_k)\times_{C_p}\C_1$ over $Z_k$, with
$c_1(L_k)=b_k^*u$. Represent $w_k$ by an integer in $[1,p-1]$.
We construct a section of
\[
        \bigoplus_{j=1}^m L_k^{\otimes j}
                  \oplus (L_k^{\otimes w_k})^{\oplus d}
\]
whose zero set is a union of circles. Choose a section
$(s_1,\ldots,s_d)$ of $(\eta^*)^{\oplus d}$ transverse to zero on $T_d$.
For $(z_1,\ldots,z_m,\xi)\in S(N_k)$ over $t\in T_d$, take
\[
       (z_1,\ldots,z_m,s_1(t)(\xi),\ldots,s_d(t)(\xi)).
\]
By \eqref{eq:fixednormal} the coordinates have the required weights.
At a zero, $z_1=\cdots=z_m=0$ and $\xi$ is a unit vector in
$\eta_t$. Thus $s_i(t)=0$ for all $i$. The first $m$ coordinates
are transverse in the sphere. In the last $d$ coordinates the
differential is $(ds_1,\ldots,ds_d)_t$ followed by evaluation at
$\xi$, a complex linear isomorphism on each copy of $\eta_t^*$.
Hence the section on $Z_k$ is transverse.

Over each zero of $(s_1,\ldots,s_d)$ we obtain the quotient of
the unit circle in $\eta_t$ by the action of weight $w_k$.
Since the base and the complex normal directions have even
real dimension, the induced orientation is the positive circle
orientation multiplied by the local sign on $T_d$. The sum of
the signs is
\[
     \pair{c_1(\eta^*)^d}{[T_d]}=(-2)^d d!
\]
by \eqref{eq:chernnumber}, including the single point for $d=0$.
For a positively oriented quotient circle $C$, the equivariant
map $z\mapsto z^{w_k}$ from the scalar circle to the circle of
weight $w_k$ induces a map of degree $w_k$ on the quotients,
since both coverings have degree $p$. The induced map pulls the
covering of $C$ back to the scalar covering. Thus
$w_k(b_k|_C)_*[C]=e_{p,1}$.

Capping $[Z_k]$ with the top Chern class and applying $(b_k)_*$
now gives, after multiplication by $w_k$,
\[
 m!w_k^{d+1}u^{m+d}\cap(b_k)_*[Z_k]=(-2)^d d!\;e_{p,1}
                          \quad\text{in }H_1(BC_p;\Z).
\]
Since $m!w_k^{d+1}$ is prime to $p$, \eqref{eq:lenscap} proves
the assertion.
\end{proof}

\begin{proof}[Proof of Theorem~\ref{thm:cyclic}(ii)]
Substituting the contributions of Lemma~\ref{lem:lens} into
\eqref{eq:excision}, we obtain
\begin{equation}\label{eq:lenssum}
 f_*[M]=\frac{(-2)^d d!}{m!}
           \left(\sum_{k\in\mathbb F_p}(s-k^2)^{-d-1}\right)e_{p,m+d+1}.
\end{equation}
By Fermat's little theorem we may replace $-d-1$ by $p-2-d$.
Since $m\leq p-2-d\leq2m-1$, the only positive multiple of
$p-1$ among the exponents of $k$ in the expansion is $2m$.
The sum of $k^{2m}$ over $\mathbb F_p$ is $-1$ and all other
terms sum to zero, including the constant term. Hence
\[
 \sum_{k\in\mathbb F_p}(s-k^2)^{-d-1}
        =(-1)^{m+1}\binom{p-2-d}{m}s^{m-1-d}
        =\binom{m+d+1}{m}s^{-d-1},
\]
where we used $s^m=-1$ and reduced the $m$ factors in the
numerator of $\binom{p-2-d}{m}$ modulo $p$.
Since $m+d+1\leq p-1$, the coefficient of $e_{p,m+d+1}$ in
\eqref{eq:lenssum} is nonzero. At the two endpoints we obtain
\[
 f_*[M]=
 \begin{cases}
 (2s\;m!)^{-1}e_{p,m+1} & n=p,\\
 -2^m e_{p,p-1} & n=2p-3 .
 \end{cases}
\]
Indeed, the sums for $d=0$ and $d=m-1$ are $(m+1)/s$ and
$(-1)^{m+1}$, respectively, and $2m\equiv-1\pmod p$.
For $p=3$ both formulas give $e_{3,2}$.
\end{proof}

\section{Forgetting the group action on a covering}\label{sec:forget}

The nonzero classes in Section~\ref{sec:example} obstruct the
extension of the principal coverings over oriented fillings. We
now ask what happens when we forget the group action.

Let $q\colon X\to M$ be a principal $C_\ell$-covering of a closed
oriented $n$-manifold, classified by $f\colon M\to BC_\ell$.
For an extension of the underlying covering we allow the monodromy
over the filling to take values in the symmetric group $S_\ell$.
Let $j_\ell\colon C_\ell\hookrightarrow S_\ell$ be the left regular
permutation representation. Since $[x,b]\mapsto b^{-1}x$ identifies
$X\times_{C_\ell}C_\ell$ with $X$ over $M$, the map $Bj_\ell\circ f$
classifies the underlying $\ell$-sheeted covering. As in the proof
of Corollary~\ref{cor:cover}, the obstructions to extension over
some oriented filling are respectively
\[
 [M,f]\in\Omega_n^{SO}(BC_\ell),\quad
 (Bj_\ell)_*[M,f]=[M,Bj_\ell\circ f]\in\Omega_n^{SO}(BS_\ell).
\]
In each case vanishing is necessary and sufficient.

\subsection{The permutation bundle}
In the two cases needed below, a Chern class of the complexified
permutation bundle detects the image of $f_*[M]$ in $H_n(BS_\ell;\Z)$.

\begin{lemma}\label{lem:permutation}
For $(\ell,r)=(4,2)$ or $(p,p-1)$ with $p$ an odd prime,
\[
 (Bj_\ell)_*\colon H_{2r-1}(BC_\ell;\Z)\longrightarrow
                          H_{2r-1}(BS_\ell;\Z)
\]
is injective.
\end{lemma}
\begin{proof}
Let $V_\ell$ be the real permutation bundle over $BS_\ell$.
The complexified regular representation is
$\bigoplus_{j=0}^{\ell-1}\C_j$, so the total Chern class of
$(Bj_\ell)^*(V_\ell\otimes\C)$ is $\prod_{j=1}^{\ell-1}(1+ju)$.
For $\ell=4$ the product is $(1+u)(1-u)(1+2u)$. For $\ell=p$
the coefficient of $u^{p-1}$ is $(p-1)!\equiv-1\pmod p$. Hence
\begin{equation}\label{eq:permutation}
         (Bj_\ell)^*(-c_r(V_\ell\otimes\C))=u^r.
\end{equation}
By \eqref{eq:character}, $\delta^{-1}(-c_r(V_\ell\otimes\C))$
restricts to $\chi\smile u^{r-1}$, which is faithful by
\eqref{eq:lenscap}. Thus $(Bj_\ell)_*$ is injective.
\end{proof}

Returning to the example in Subsection~\ref{subsec:four}, we have
$p_1(V_4)=-c_2(V_4\otimes\C)$. Combining \eqref{eq:cap} with
\eqref{eq:permutation}, we obtain
\[
 \pair{\delta^{-1}p_1(V_4)}{(Bj_4\circ f)_*[M]}
     =\chi(u\cap f_*[M])=1/2\quad\text{in }\Q/\Z.
\]
Thus the four-sheeted covering does not extend over any oriented
filling, completing the proof of Theorem~\ref{thm:cyclic}(i).

\subsection{The first obstruction for an odd prime}
Now let $\ell=p$ be an odd prime. We consider both extension
problems in dimensions $n\leq2p-3$. If $M$ is almost flat, then $[M]=0$
in $\Omega_n^{SO}$ by Theorem~\ref{thm:bounds}. Hence $[M,f]$
belongs to $\widetilde\Omega_n^{SO}(BC_p)$, the kernel of the
homomorphism induced by $BC_p\to *$. We use a criterion of Conner
and Floyd for vanishing in the reduced group.

For $x=[N,b]\in\widetilde\Omega_n^{SO}(BC_p)$ and
$I=(i_1,\ldots,i_l)$ with $4|I|<n$, define
\begin{equation}\label{eq:pontryaginimages}
 \mu_I(x)=b_*\big(p_I(N)\cap[N]\big)\in H_{n-4|I|}(BC_p;\Z),\quad
 p_I(N)=p_{i_1}(N)\cdots p_{i_l}(N).
\end{equation}
In particular $\mu_\varnothing(x)=b_*[N]$. The homomorphisms
$\mu_I$ are well defined since the Pontryagin classes extend
over a bordism. For $0<n<2p-2$ we have
\[
              x=0\quad\Longleftrightarrow\quad
              \mu_I(x)=0\text{ for every }I .
\]
Indeed, the reduced group is zero in even dimensions
\cite[(34.2)]{CF64}. In odd dimensions Conner and
Floyd~\cite[(34.5)]{CF64} detect $x$ by the mod-$p$ numbers
\[
 \pair{b^*v\;p_I(N)}{[N]_p}
      =\pair{v}{\mu_I(x)\bmod p},\quad
       v\in H^{n-4|I|}(BC_p;\mathbb F_p),
\]
where we reduce $p_I(N)$ modulo $p$. By \eqref{eq:cyclicgroups}
and the coefficient exact sequence, reduction modulo $p$ induces
an isomorphism on the homology of $BC_p$ in positive odd degrees.
Thus the $\mu_I$ detect $x$ integrally. In particular $px=0$
for $0<n<2p-2$.

For the holonomy covering of an almost flat $M$, let $p_I(\rho)$
denote the Pontryagin monomial of $EC_p\times_{C_p}\gL$.
By \eqref{TMclass-eq} and the projection formula,
\[
           \mu_I([M,f])=p_I(\rho)\cap f_*[M],
\]
just as for the Stiefel-Whitney classes in Lemma~\ref{lem:detect}.
Consequently, for $n\leq2p-3$ we have $[M,f]=0$ if and only if
$f_*[M]=0$. In every positive even dimension $[M,f]=0$ by
\cite[(34.2)]{CF64}.

For the underlying covering we need to determine the kernel of
the homomorphism induced by $Bj_p$. We do so for the entire
reduced bordism group in the relevant dimensions.

\begin{proposition}\label{prop:forget}
For $0<n<2p-3$ the homomorphism
\[
 (Bj_p)_*\colon\widetilde\Omega_n^{SO}(BC_p)\longrightarrow
                          \widetilde\Omega_n^{SO}(BS_p)
\]
is zero. For $n=2p-3$ the kernel of $(Bj_p)_*$ consists
precisely of the classes with zero image in $H_n(BC_p;\Z)$.
\end{proposition}
\begin{proof}
Take $0<n\leq2p-3$ and $x=[N,b]\in\widetilde\Omega_n^{SO}(BC_p)$.
For $a\in\mathbb F_p^\times$ let $\varphi_a\colon C_p\to C_p$
send $g$ to $g^a$. The permutation $h\mapsto\varphi_a(h)$ of $C_p$
conjugates $j_p$ to $j_p\varphi_a$. Consequently, if we sum over the automorphisms,
we obtain
\begin{equation}\label{eq:conjugation}
 y=\sum_{a\in\mathbb F_p^\times}(B\varphi_a)_*x,\quad
 (Bj_p)_*y=(p-1)(Bj_p)_*x=-(Bj_p)_*x,
\end{equation}
since $px=0$.

We may assume $n$ odd. Write $n-4|I|=2r-1>0$.
Since $(B\varphi_a)^*u=au$ by the definition of $\C_1$, we have
$(B\varphi_a)^*u^r=a^ru^r$. Hence \eqref{eq:character} implies
that $(B\varphi_a)_*$ acts by $a^r$ on $H_{2r-1}(BC_p;\Z)$.
By \eqref{eq:pontryaginimages},
\[
 \mu_I(y)=\left(\sum_{a\in\mathbb F_p^\times}a^r\right)\mu_I(x).
\]
The sum vanishes modulo $p$ for $1\leq r<p-1$. Equality $r=p-1$ requires
$n=2p-3$ and $I=\varnothing$. Thus $y=0$ if $n<2p-3$, or if
$n=2p-3$ and $b_*[N]=0$. Apply \eqref{eq:conjugation}.
Conversely, in dimension $2p-3$, $(Bj_p)_*x=0$ implies
$(Bj_p)_*b_*[N]=0$, so $b_*[N]=0$ by Lemma~\ref{lem:permutation}.
\end{proof}

\begin{proof}[Proof of Theorem~\ref{thm:cyclic}(iii)]
For $n\leq2p-3$ the criterion for principal $C_p$-coverings
follows from \eqref{eq:pontryaginimages} as above. Since $[M]=0$
by Theorem~\ref{thm:bounds}, Proposition~\ref{prop:forget} settles
the corresponding question for the underlying covering.

Finally, Lemma~\ref{lem:primebound} implies $n\geq p$ for holonomy $C_p$.
In the family of Subsection~\ref{subsec:odd}, write $p=2m+1$.
By \eqref{eq:lenssum}, the choices $d=0$ and $d=m-1$ give
$f_*[M]\ne0$ in dimensions $p$ and $2p-3$, respectively.
Hence both lower bounds are attained.
\end{proof}

\end{document}